\documentclass[11pt,reqno,tbtags,a4paper]{amsart}
\usepackage[utf8]{inputenc}
\usepackage{amsmath,amssymb,amsthm,mathtools}
\usepackage{url}
\usepackage[square,numbers]{natbib}
\bibpunct[, ]{[}{]}{;}{n}{,}{,}
\usepackage[hidelinks]{hyperref}
\hypersetup{
  pdftitle={Logarithmic Hausdorff measures for contracted rotations},
  pdfauthor={Svante Janson and Anders \"Oberg}
}

\title[Logarithmic Hausdorff measures for contracted rotations]
{Logarithmic Hausdorff measures \\ for contracted rotations}
\author{Svante Janson}
\address[Svante Janson]{Department of Mathematics, Uppsala University,
  Box 524, SE-751~20 Uppsala, Sweden}
\email{svante.janson@math.uu.se}
\author{Anders \"Oberg}
\address[Anders \"Oberg]{Department of Mathematics, Uppsala University,
  Box 524, SE-751~20 Uppsala, Sweden}
\email{anders@math.uu.se}

\numberwithin{equation}{section}
\renewcommand\le{\leq}
\renewcommand\ge{\geq}
\renewcommand\leq{\leqslant}
\renewcommand\geq{\geqslant}
\allowdisplaybreaks
\newtheorem{theorem}{Theorem}[section]
\newtheorem{corollary}[theorem]{Corollary}
\newtheorem{lemma}[theorem]{Lemma}
\newtheorem{proposition}[theorem]{Proposition}
\theoremstyle{definition}
\newcommand\xqed[1]{%
    \leavevmode\unskip\penalty9999 \hbox{}\nobreak\hfill
    \quad\hbox{#1}}
\newtheorem{remarkqqq}[theorem]{Remark}
\newenvironment{remark}{\begin{remarkqqq}}
  {\xqed{$\triangle$}\end{remarkqqq}}
\newtheorem{exampleqqq}[theorem]{Example}
\newenvironment{example}{\begin{exampleqqq}}
  {\xqed{$\triangle$}\end{exampleqqq}}
\theoremstyle{remark}

\newcommand{\R}{\mathbb R}
\newcommand{\N}{\mathbb N}
\newcommand{\Q}{\mathbb Q}
\newcommand{\Hb}{\mathcal H}
\newcommand{\Lpm}{\Lambda_{\pm}}
\newcommand{\Ea}{\mathcal E_a}
\newcommand{\Leb}{\operatorname{Leb}}
\newcommand{\diam}{\operatorname{diam}}
\newcommand{\diamF}{\diam_{\mathrm F}}
\newcommand{\dimH}{\dim_{\mathrm H}}
\newcommand{\cyl}{\mathcal I}
\newcommand{\CF}{\mathcal K}
\newcommand{\Irr}{\mathbb I}
\newcommand{\irr}{{\mathrm{irr}}}
\newcommand{\dF}{d_{\mathrm F}}
\newcommand{\dimF}{\dim_{\mathrm H}^{\mathrm F}}
\newcommand{\dimlog}{\dim_{\log}}

\newcommand{\refT}[1]{Theorem~\ref{#1}}
\newcommand{\refTs}[1]{Theorems~\ref{#1}}
\newcommand{\refC}[1]{Corollary~\ref{#1}}

\newcommand{\refL}[1]{Lemma~\ref{#1}}
\newcommand{\refLs}[1]{Lemmas~\ref{#1}}
\newcommand{\refR}[1]{Remark~\ref{#1}}

\newcommand{\refS}[1]{Section~\ref{#1}}

\newcommand{\refE}[1]{Example~\ref{#1}}

\newcommand\oi{\ensuremath{[0,1]}}
\newcommand\bbR{\mathbb R}

\newcommand\bbN{\mathbb N}
\newcommand\bbT{\mathbb T}
\newcommand\bbQ{\mathbb Q}
\newcommand\bbZ{\mathbb Z}
\newcommand\ga{\alpha}
\newcommand\gb{\beta}
\newcommand\gd{\delta}
\newcommand\gD{\Delta}

\newcommand\kk{\kappa}
\newcommand\gl{\lambda}

\newcommand\go{\omega}

\newcommand\gs{\sigma}

\newcommand\cD{\mathcal D}

\newcommand\cJ{\mathcal J}
\newcommand\cK{\mathcal K}

\newcommand\cS{{\mathcal S}}

\newcommand\eps{\varepsilon}

\newcommand\bigpar[1]{\bigl(#1\bigr)}

\newcommand\biggpar[1]{\biggl(#1\biggr)}

\newcommand\qw{^{-1}}
\newcommand\ceil[1]{\lceil#1\rceil}
\newcommand\lrceil[1]{\left\lceil#1\right\rceil}
\newcommand\floor[1]{\lfloor#1\rfloor}

\newcommand\norm[1]{\lVert#1\rVert}
\newcommand\frax[1]{\{#1\}}
\newcommand\set[1]{\ensuremath{\{#1\}}}
\newcommand\bigset[1]{\ensuremath{\bigl\{#1\bigr\}}}
\newcommand\phirho{\phi_\rho}
\newcommand\hh{\widehat h}
\newcommand\tu{\widetilde u}
\newcommand\ntoo{\ensuremath{{n\to\infty}}}
\newcommand\chr{r^-}
\newcommand\downto{\downarrow}
\newcommand\goy{{\go^-}}
\newcommand\WR{W^\ast}
\newcommand\limsuppq{\limsup_{p,q}}

\begin{document}

\begin{abstract}
Fix $0<a<1$. For the contracted rotation $x\mapsto\{ax+b\}$ on
$[0,1]$, each irrational rotation number $\rho\in(0,1)$ occurs at
a unique parameter \mbox{$b=g_a(\rho)\in(1-a,1)$}.  The set $\Ea$ of these
parameters and the corresponding Cantor attractors are known to have
Hausdorff dimension zero.

We use the logarithmic gauges \mbox{$h_\beta(t)=(\log(e/t))^{-\beta}$},
$\beta>0$.  For every set $E$ of irrational rotation numbers, we show
that the $h_\beta$-measure of $g_a(E)$ is $(\log(1/a))^{-\beta}$ times
the $\beta$-dimensional Hausdorff measure of $E$ in the Farey metric
in which two distinct irrationals have distance $1/q$ if $q$ is the least
denominator of a rational between them.

Thus $\Ea$ has logarithmic dimension $2$ and zero $h_2$-measure.
For the set of 
rotation numbers of irrationality exponent $\tau$, $2<\tau<\infty$,
the corresponding parameter set has logarithmic dimension
\mbox{$t=2/(\tau-1)$} and non-$\sigma$-finite $h_t$-measure.

For any irrational rotation number $\rho$,
the attractor of the contracted rotation
has finite $h_1$-measure, which is positive precisely
when $\rho$ has bounded partial quotients
in its continued fraction expansion.
For each irrational $\rho$
we construct a continuous doubling gauge for which the attractor has
positive finite measure.  
The corresponding normalized measure is independent of the
gauge and equals the invariant probability measure.
\end{abstract}


\maketitle
{\small
\setlength{\baselineskip}{10.25pt}
\tableofcontents
}

\section{Introduction}

We consider the contracted rotation on $[0,1]$ given by
\begin{equation}\label{f}
  f(x):=\{ax+b\},
\end{equation}
where $\{\,\cdot\,\}$ denotes the fractional part, $0<a<1$ and
\begin{equation}\label{b}
  1-a<b<1.
\end{equation}
At the discontinuity of $f$ we allow both one-sided values, $0$ and $1$,
and write $f_\pm$ for the resulting multivalued map
(Section~\ref{SSinvariant}).  The rotation number $\rho=\rho(a,b)$ is
the limiting proportion of steps at which $1$ is subtracted from $ax+b$.
This limit exists and is independent of the initial point and of the
choices made at the discontinuity \cite[Theorem~2.14]{JO}.

For fixed $a$, the rotation number takes each rational value in $(0,1)$
on an interval of parameters $b$, and each irrational value at a single
parameter $b=g_a(\rho)$.  In the rational case every orbit approaches
the same periodic cycle.  In the irrational case the $\omega$-limit set
of every orbit is the same Cantor set $\Lpm$, which we call the
\emph{attractor} \cite[Theorems~7.4 and~8.2, Remark~8.4]{JO}.

We study both the attractor $\Lpm$ for a given irrational $\rho$
and the exceptional set $\Ea=g_a(\Irr)$ of parameters for which a
Cantor attractor occurs, where \mbox{$\Irr:=(0,1)\setminus\Q$}.
Both sets have Hausdorff dimension zero
\cite[Theorems~6.1 and~6.3]{JO}.  For $\Ea$ this was also proved by
Laurent and Nogueira~\cite[Theorem~5]{LN18}.
To measure these sets we use the logarithmic gauges
\mbox{$h_\beta(t):=(\log(e/t))^{-\beta}$}, $\beta>0$.  Thus, in computing
$\Hb_{h_\beta}$, a covering interval of length $t$ contributes
$h_\beta(t)$ in place of the usual $t^\beta$.  The \emph{logarithmic
dimension} $\dimlog E$ of a set $E$ is the infimum of all $\beta>0$
for which $\Hb_{h_\beta}(E)=0$.

The gauges $h_1$ and $h_2$ arise naturally from two simple covers.
Removing the $n$ largest gaps of the attractor from $[0,1]$ leaves
$n+1$ closed intervals of total length $a^n$ (\refL{lem:Fn}).
For the exceptional set, consider the partition of $[0,1]$ by the
reduced fractions of denominator at most $n$.  There are $O(n^2)$
intervals in this partition, and the irrational rotation numbers in any
one of them correspond to parameters lying in an interval of length
$O_a(a^n)$ (\refL{lem:fa-height}).  Since
$h_\beta(a^n)\asymp_{a,\beta}n^{-\beta}$, these covers give
$\Hb_{h_1}(\Lpm)<\infty$ and $\Hb_{h_2}(\Ea)<\infty$, as shown in
\cite[Section~6]{JO}.  We shall show that $\Hb_{h_1}(\Lpm)>0$ precisely
when $\rho$ has bounded partial quotients
in its continued fraction expansion, 
whereas $\Hb_{h_2}(\Ea)=0$ for every $a$.

We can express the $h_\beta$-measure of any subset of $\Ea$ exactly
in terms of the corresponding rotation numbers.  For $x<y$ in $\Irr$,
let $Q(x,y)$ be the least denominator of a rational strictly between
$x$ and $y$.
This is the first positive integer $m$ for which $\lceil mx\rceil$ and
$\lceil my\rceil$ differ.  By \refL{lem:fa-height},
$|g_a(x)-g_a(y)|\asymp_a a^{Q(x,y)}$.  Taking logarithms and
writing $\dF(x,y):=1/Q(x,y)$ for the Farey metric
(\refS{subsec:Farey}),
we obtain
\begin{equation}
  h_1\bigl(|g_a(x)-g_a(y)|\bigr)
  \sim \frac{\dF(x,y)}{\log(1/a)}
  \qquad\text{as }\dF(x,y)\to0,
\end{equation}
uniformly in $x$ and $y$.  Since $h_\beta=h_1^\beta$, we can apply
this estimate to the diameters of the sets in a cover to obtain
the identity (\refT{thm:fa-transfer})
\begin{equation}\label{nov5}
  \Hb_{h_\beta}(g_a(E))
  =\bigl(\log(1/a)\bigr)^{-\beta}\Hb^\beta_{\mathrm F}(E),
  \qquad E\subseteq\Irr,\quad\beta>0,
\end{equation}
where $\Hb^\beta_{\mathrm F}$ denotes Hausdorff measure in the Farey
metric.  In particular, $\dimlog g_a(E)$ is independent of $a$.

Bonahon and
Zhu~\cite[Appendix]{BonahonZhu04} proved that
$(\Irr,\dF)$ has Hausdorff dimension $2$ and zero $2$-dimensional
Hausdorff measure.  Taking $E=\Irr$ in \eqref{nov5} therefore gives
$\dimlog\Ea=2$ and $\Hb_{h_2}(\Ea)=0$ (\refT{thm:exceptional}).
We also give a direct proof using continued fractions.

The number $Q(x,y)$ has another interpretation.  It is the least $n$
for which the Sturmian subshifts of slopes $x$ and $y$ have different
sets of subwords of length $n$ (see \refR{rem:sturmian}).

For a fixed irrational rotation number $\rho$, we also consider the
coding map $\phi_\rho\colon[0,1]\to[0,1]$.  This map is strictly
increasing and takes orbits of the rotation $x\mapsto\{x+\rho\}$ on
$[0,1)$ to orbits of the contracted rotation.  More precisely,
\begin{equation}
  f_-(\phi_\rho(x))=\phi_\rho(\{x+\rho\}),\qquad 0\le x<1,
\end{equation}
where $f_-$ takes the value $0$ at the discontinuity.
The image of $\phi_\rho$ differs from $\Lpm$ only
by countably many endpoints of gaps (see Section~\ref{SSinvariant}).

We can compare the measures of $\phi_\rho(E)$ and $g_a(E)$
with the Hausdorff measure of $E$ in the Euclidean metric.  Suppose
first that $\rho$ is of \emph{bounded type},
that is, the partial quotients in its continued fraction expansion
are bounded.  Let $\CF_A$ consist of the irrationals in $(0,1)$
whose partial quotients belong to a fixed finite set $A\subset\N$
with $|A|\ge2$.  For every $s>0$,
Theorems~\ref{thm:ph-transfer} and~\ref{thm:parameter-transfer} give
\begin{align}
  \Hb_{h_s}\bigl(\phi_\rho(E)\bigr)
     &\asymp_{a,\rho,s}\Hb^s(E), && E\subseteq[0,1],\label{nov2}\\
  \Hb_{h_{2s}}\bigl(g_a(E)\bigr)
     &\asymp_{a,A,s}\Hb^s(E), && E\subseteq\CF_A.\label{nov3}
\end{align}
In particular, if $E\subseteq\CF_A$ has Hausdorff dimension $d$, then
$\phi_\rho(E)$ and $g_a(E)$ have logarithmic dimensions $d$ and $2d$,
respectively.  Both measure comparisons hold for an arbitrary doubling
gauge $u$ in place of $t^s$, with $u\circ h_1$ as the gauge on
$\phi_\rho(E)$ and $u\circ h_2$ on $g_a(E)$.

To see why the exponents in \eqref{nov2} and \eqref{nov3} differ,
note that when $\rho$ is of bounded type the points $\{m\rho\}$, $1\le m\le n$, divide $[0,1]$ into intervals
of lengths comparable to $1/n$
(\refL{lem:rn2}).
The coding map sends the interior of each such interval into an
interval of length at most $a^n$ 
(Lemmas~\ref{lem:Fn} and~\ref{lem:components}).
For the parameter map, the corresponding estimate is
$Q(x,y)\asymp_A |x-y|^{-1/2}$ for distinct $x,y\in\CF_A$.
Thus $h_2(|g_a(x)-g_a(y)|)$ is comparable to $|x-y|$
(Proposition \ref{prop:parameter-mod} and Lemma \ref{lem:fa-height}).

The dimension formulas hold under weaker assumptions on the partial
quotients.
Recall that the \emph{irrationality exponent} of $x\in\Irr$ is the
supremum of all $v$ for which \mbox{$|x-p/q|<q^{-v}$} for infinitely many
reduced fractions $p/q$.  Write $J_\tau$ for the set of $x\in\Irr$
with irrationality exponent $\tau$.  The set $J_2$ contains every
$x\in\Irr$ of bounded type and has full
Lebesgue measure in $(0,1)$ (\refR{rem:ph-typical}).
Theorems~\ref{thm:ph-dimension} and~\ref{thm:dim-doubling} give
\begin{align}
  \dimlog\phi_\rho(E)&=\dimH E, && E\subseteq[0,1],\quad \rho\in J_2,
       \label{nov8}\\
  \dimlog g_a(E)&=2\dimH E, && E\subseteq J_2.\label{nov6}
\end{align}

The measure comparison \eqref{nov3} does not extend to all subsets of
$J_2$.  For example, $\Hb^1(J_2)=1$, whereas $\Hb_{h_2}(g_a(J_2))=0$
(\refR{rem:ph-typical} and \refT{thm:exceptional}).

In the Euclidean metric, $J_\tau$ has Hausdorff dimension $2/\tau$
for $2\le\tau<\infty$ \cite{Guting63}.  In the Farey metric,
\eqref{nov5} and \refT{thm:irr-spectrum} give
\begin{equation}\label{nov7}
  \dimF J_\tau=\dimlog g_a(J_\tau)=\frac{2}{\tau-1},
  \qquad 2\le\tau\le\infty,
\end{equation}
with value zero for the Liouville class $J_\infty$.  For finite $\tau$,
put $t=2/(\tau-1)$.  The restriction of $\Hb_{\mathrm F}^t$ to
$J_\tau$ is zero when $\tau=2$ and non-$\sigma$-finite when $\tau>2$.
By \eqref{nov5} the same holds for $\Hb_{h_t}$ on $g_a(J_\tau)$.
To prove non-$\sigma$-finiteness we apply the mass transference
principle of Beresnevich and Velani~\cite{BV06} to intervals about
the rationals.

We return to the attractor.  For each irrational $\rho$ we construct
a continuous doubling gauge $\hh_{a,\rho}$ such that
\begin{equation}\label{nov1}
  0<\Hb_{\hh_{a,\rho}}(\Lpm)<\infty
\end{equation}
(\refT{thm:phase}).
To describe one such gauge, consider 
the $n+1$ intervals left
after removing the $n$ largest gaps of the attractor.  Their invariant
masses, in order, are the lengths of the intervals into which the
points $\{m\rho\}$, $1\le m\le n$, divide $[0,1]$
(\refL{lem:components}).  If~$r_n$ is the largest of these masses,
we can take $\hh_{a,\rho}(a^n)=r_n$ for every $n$, 
and extend this suitably to a continuous doubling gauge.
A simpler, discontinuous gauge is a step function defined in terms
of the convergent denominators of $\rho$. 
For any gauge giving $\Lpm$ positive and finite measure, the normalized
Hausdorff measure on $\Lpm$ is the invariant probability measure.

When $\rho$ is of bounded type, both gauges are comparable to $h_1$.
Otherwise there are successive convergent denominators $q,Q$ with
$Q/q$ arbitrarily large.  For $q\le n<Q$, at least $n-q$ of the $n+1$
intervals covering the attractor remain unchanged when $n$ is
increased to $Q-1$, and thus have length at most $a^{Q-1}$ (see the proof of
\refL{lem:ph-two-scale}).  Taking $n=\lfloor\sqrt{qQ}\rfloor$ gives a
cover of $h_1$-cost $O_a(\sqrt{q/Q})$, and hence
$\Hb_{h_1}(\Lpm)=0$ (\refT{thm:ph-critical}).

Lebesgue-almost every $\rho$ belongs to $J_2$ and has unbounded
partial quotients.  For these rotation numbers the attractor has logarithmic
dimension $1$ by \eqref{nov8} and zero $h_1$-measure
(\refR{rem:ph-typical}).  For $\rho\in J_\tau$ we have the bounds
(\refT{thm:ph-exps})
\begin{equation}\label{nov9}
  \frac{1}{\tau-1}\le\dimlog\Lpm
  \le\frac{1}{\sqrt{\tau-1}}.
\end{equation}
In particular, the attractor has logarithmic dimension zero when
$\rho$ is a Liouville number.

In \cite[Problems~6.4 and~6.5]{JO} we asked whether one could find
a gauge giving the attractor positive measure, even for a single choice
of parameters, and whether the estimates for $\Ea$ could be sharpened.
Theorems~\ref{thm:phase}, \ref{thm:ph-critical} and~\ref{thm:exceptional}
answer these questions.

For earlier work on contracted rotations, see
\cite{Bugeaud93,BugeaudConze99}, and for Diophantine properties of
points in their invariant Cantor sets, see \cite{BKLN}.  Gaiv\~ao
\cite{Gaivao25} proved that the exceptional parameter set has
Hausdorff dimension zero for a broader class of piecewise affine
contractions.

Section~\ref{sec:main-results} gives the full statements.
Sections~\ref{sec:phase} and~\ref{sec:parameter} contain the proofs
for the attractor and the exceptional parameter set, respectively.

\section{Notation and other preliminaries}\label{sec:preliminaries}

\subsection{General notation}\label{SSnot}

We use $\N:=\{1,2,\dots\}$ and recall that $\Irr:=(0,1)\setminus\Q$.
We put $1/\infty:=0$.

For $x\in\R$, let $\floor x$ and $\ceil x$ denote the largest integer
$\le x$ and the smallest integer $\ge x$, respectively.  We write
$\frax x:=x-\floor x$ for the fractional part of $x$ and
$\|x\|:=\min_{\ell\in\bbZ}|x-\ell|$ for the distance to the nearest
integer.

We denote Lebesgue measure by $\Leb$ and write $|J|=\Leb(J)$ for a
measurable set $J\subseteq\bbR$.  For an interval $J$, including a singleton,
$|J|$ thus denotes its length.
We also write $|A|$ for the number of elements of a finite set $A$.
(There should be no risk of confusion.)

Positive constants are denoted by $C,D,C',C_1,C_2,\dots$.  We write
$X\ll_{u,v}Y$ when $X\le C_{u,v}Y$ for a constant depending only on
$u,v$, and $X\asymp_{u,v}Y$ when $X\ll_{u,v}Y$ and $Y\ll_{u,v}X$.
Without subscripts, constants may depend on the parameters fixed in
the surrounding context.

\subsection{Hausdorff measures and dimensions}\label{SSHausdorff}
We call a function $h:(0,\infty)\to(0,\infty)$ a \emph{Hausdorff
gauge} if it is non-decreasing and $h(t)\to0$ as $t\downarrow0$.
We put $h(0)=0$.  We allow discontinuous gauges, including step
functions.

Let $h$ be a Hausdorff gauge and $E$ a set in a metric space.
For $\delta>0$, let $\Hb_h^\delta(E)$ be the infimum of
$\sum_j h(\diam(U_j))$ over countable covers $\set{U_j}_j$ of $E$
with $\diam(U_j)\le\delta$ for every $j$.
The \emph{Hausdorff measure} of $E$ with gauge $h$ is
\begin{align}\label{Hb}
  \Hb_h(E):=\lim_{\delta\downarrow0}\Hb_h^\delta(E)
=\sup_{\delta>0}\Hb_h^\delta(E)
\in[0,\infty].
\end{align}
This defines an outer measure on all subsets of the metric space.
Its restriction to the Borel sets is a measure.  When $h(t)=t^s$,
we write $\Hb^s$ and $\Hb^{s,\delta}$ for $\Hb_h$ and $\Hb_h^\delta$,
respectively.  The \emph{mesh} of a cover $\set{U_j}$ is
$\sup_j\diam(U_j)$.
We use the convention $\diam(\emptyset)=0$.

Only the values of a gauge near zero affect the Hausdorff measure, so
gauges defined on a small interval can be extended to $(0,\infty)$ in any
non-decreasing way.  For subsets of $\R$ we may use covers by closed
intervals, since replacing a set by the smallest closed interval
containing it preserves its diameter.  For subsets of $[0,1]$ we may take the covering sets to be
subintervals of $[0,1]$.  Singletons have zero measure for every gauge.

Throughout,
\begin{align}\label{LL}
  L(t):=\log(e/t),\qquad h_\beta(t):=L(t)^{-\beta}
  \qquad(0<t\le1,\ \beta>0).
\end{align}
We put $h_\beta(0)=0$ and extend both functions by
$L(t)=h_\beta(t)=1$ for $t\ge1$.  Thus
$h_\beta(t)\asymp|\log t|^{-\beta}$ as $t\downarrow0$.

A gauge $u$ is \emph{doubling} if $u(2t)\le D u(t)$ for some
$D<\infty$ and all sufficiently small $t>0$.
By modifying $u$ away from zero, we may assume that the inequality
holds for all $t>0$.
Iteration gives
$u(Ct)\ll_{u,C} u(t)$ for each fixed $C>0$ and small $t>0$.
Note that the gauges $t^\gb$ and $h_\gb(t)$ ($\gb>0$) are doubling.

The \emph{Hausdorff dimension} $\dimH(E)$ of a set $E$ in a metric space
is defined by
\begin{align}\label{dimH}
  \dimH(E):=\inf\set{s>0:\Hb^s(E)=0}.
\end{align}
We similarly define the \emph{logarithmic dimension} by
\begin{align}\label{dimlog}
  \dimlog(E):=\inf\set{\gb>0:\Hb_{h_\gb}(E)=0}.
\end{align}
As usual, we define $\inf\emptyset=\infty$.
We recall (without proofs) the following standard results.

\begin{lemma}\label{lem:gauge-comparison}
Let $h$ and $k$ be Hausdorff gauges and let $E$ be a set in a metric space.
If\/ $h(t)/k(t)\to0$ as $t\downarrow0$ and $\Hb_k(E)<\infty$, then $\Hb_h(E)=0$.
If\/ $h(t)/k(t)\to\infty$ as $t\downarrow0$ and
$\Hb_k(E)>0$, then $\Hb_h(E)=\infty$.
\end{lemma}

\begin{corollary}\label{cor:dim}
Let\/ $E$ be a set in a metric space.
Then
\begin{align}\label{dimH00}
\Hb^s(E)=\infty \text{ if } 0<s<\dimH(E)
\quad\text{and}\quad
\Hb^s(E)=0 \text{ if }s>\dimH(E)
\end{align}
and similarly
\begin{align}\label{dimlog00}
\Hb_{h_\gb}(E)=\infty \text{ if } 0<\gb<\dimlog(E)
\quad\text{and}\quad
 \Hb_{h_\gb}(E)=0 \text{ if }\gb>\dimlog(E).
\end{align}
Consequently, if $0<\Hb^s(E)<\infty$ for some $s>0$, then
$\dimH(E)=s$.  Similarly, if $0<\Hb_{h_\gb}(E)<\infty$ for some
$\gb>0$, then $\dimlog(E)=\gb$.
\end{corollary}

\begin{lemma}\label{Lstable}
Let $E=\bigcup_{n=1}^\infty E_n$ be a countable union of sets in a metric space.
Then
\begin{align}\label{stable}
  \dimH(E)=\sup_{n\ge1}\dimH(E_n).
\end{align}
\end{lemma}
This property is called \emph{countable stability}.

\subsection{The Farey metric}\label{subsec:Farey}
The \emph{Farey sequence} of order $v\in\N$ consists of the reduced
fractions $p/q$ with $0\le p\le q\le v$, arranged in increasing order
(see e.g.\ \cite[Chapter~III]{HardyW}).
For a reduced fraction $p/q\in(0,1)$, we call its two neighbours
in the Farey sequence of order $q$ its \emph{Farey parents}.
Denoting them by $p_-/q_-$ and $p_+/q_+$, we have
\begin{align}\label{tuna}
  p=p_-+p_+, \qquad q=q_-+q_+.
\end{align}
Any two neighbours $p_1/q_1<p_2/q_2$ in a Farey sequence satisfy
$p_2q_1-p_1q_2=1$.

For $x<y$ in $\Irr$, put
\begin{equation}\label{eq:fa-distance}
  Q(x,y):=\min\left\{q\in\N:\ \frac pq\in(x,y)
\quad\text{for some }p\in\N
\right\},
  \qquad \dF(x,y):=Q(x,y)^{-1}.
\end{equation}
For $x>y$ we let $Q(x,y):=Q(y,x)$ and $\dF(x,y):=\dF(y,x)$, 
and we put $\dF(x,x):=0$.
For irrational $x<y<z$,
we have
$Q(x,z)=\min\{Q(x,y),Q(y,z)\}$, so $\dF$ is an ultrametric on $\Irr$,
which we call the \emph{Farey metric}.
This is the metric denoted by $\delta$ in the appendix of
\cite{BonahonZhu04}; see also \cite[Section 3.1]{BBT26}.
We denote Hausdorff measures in $(\Irr,\dF)$ by
$\Hb^\beta_{\mathrm F}$ for the power gauges $t^\gb$ and by
$\Hb^{\mathrm F}_u$ for general gauges $u$.  We write $\dimF$ for
the corresponding Hausdorff dimension.

\subsection{Continued fractions and irrationality exponents}
We write simple continued fractions as $[0;a_1,a_2,\dots]$, with
\emph{partial quotients}
$a_i\in\N$, and represent $0$ by the empty expansion $[0]$.
Every $x\in(0,1]$ has a finite or infinite continued fraction expansion.
The expansion is infinite precisely when $x$ is irrational, in which
case it is unique.  We also call the partial quotients the
\emph{continued fraction digits} of $x$.
The \emph{convergents} $p_k/q_k:=[0;a_1,\dots,a_k]$ ($k\ge0$),
written in lowest terms, satisfy the recurrences
\begin{align}\label{pq}
  p_k=a_kp_{k-1}+p_{k-2},\qquad
  q_k=a_kq_{k-1}+q_{k-2}\qquad(k\ge1),
\end{align}
and initial values $p_{-1}:=1$, $q_{-1}:=0$, $p_0:=0$, $q_0:=1$.
We call the $q_k$ the \emph{convergent denominators} of $x$.
An irrational number is of \emph{bounded type} if its partial quotients
are bounded.

For a finite word $\omega=a_1\cdots a_n\in\N^n$ of length
$|\go|:=n\ge0$, put
\begin{equation}
  \label{cyl1}
  \cyl(\omega):=\overline{\bigset{x\in\Irr:x=[0;a_1,\dots,a_n,a_{n+1},\dots]
\text{ for some $a_{n+1},\dots\in\bbN$}}}.
\end{equation}
Thus $\cyl(\go)$ consists of the numbers in $[0,1]$ having a finite
or infinite continued fraction expansion beginning with $\go$.
We call $\cyl(\go)$ the \emph{cylinder} determined by $\go$.
Let $p_\omega/q_\omega$ be the value (in lowest terms)
of the continued fraction $[0;a_1,\dots,a_n]$.  This is the $n$th
convergent of any expansion beginning with $\go$.
In particular,
$\cyl(\emptyset)=[0,1]$
and
$(p_\emptyset,q_\emptyset)=(p_0,q_0)=(0,1)$.
If $|\go|\ge1$, let $\goy:=a_1\cdots a_{n-1}$ be the word obtained
by deleting the last digit of $\go$.  For the empty word
$\go=\emptyset$,
$\goy$ is undefined, but we interpret $p_{\omega^-}$ and
$q_{\omega^-}$ as $p_{-1}=1$ and $q_{-1}=0$, respectively.

The cylinder $\cyl(\go)$ is a closed interval with endpoints $p_\go/q_\go$
and $(p_\go+p_\goy)/(q_\go+q_\goy)$.
The cylinder length is thus
\begin{equation}\label{eq:cyl-length}
  |\cyl(\omega)|=\frac{1}{q_\omega(q_\omega+q_{\omega^-})}.
\end{equation}

The \emph{irrationality exponent} of $x\in\Irr$ is
\begin{align}\label{irr}
  \mu_{\mathrm{irr}}(x):=\sup\left\{v>0:\
  \left|x-\frac pq\right|<q^{-v}
  \text{ for infinitely many reduced }p/q\right\}.
\end{align}
Here and below we take denominators to be positive.
Every irrational number has irrationality exponent at least $2$.
Put
\begin{align}
  J_\tau:=\{x\in\Irr:\mu_{\mathrm{irr}}(x)=\tau\},
  \qquad 2\le\tau\le\infty.
\end{align}
Thus
$J_\infty$ is the class of Liouville numbers.

The following formula
(see G\"uting~\cite[p.~383]{Guting65})
expresses the irrationality exponent in terms of
the convergent denominators.
We give a proof for completeness.
\begin{lemma}
  Let $x\in\Irr$ and let its convergents be $p_k/q_k$.
Then
\begin{equation}\label{eq:irr-denominators}
  \mu_{\mathrm{irr}}(x)
  =1+\limsup_{k\to\infty}\frac{\log q_{k+1}}{\log q_k}.
\end{equation}
In particular, an irrational number of bounded type
has irrationality exponent $2$.
\end{lemma}
\begin{proof}
Every reduced fraction $p/q$ with $|x-p/q|<1/(2q^2)$ is a convergent
(see e.g.\ \cite[Theorem~184]{HardyW}).
Thus, for fixed $v>2$ and all sufficiently large $q$, every reduced
$p/q$ with $\left|x-\frac pq\right|<q^{-v}$ is a convergent.
For the convergents we have, by \cite[Theorems~163 and~171]{HardyW},
\begin{align}\label{qkqk+1}
\frac{1}{2q_kq_{k+1}}
\le
  \frac{1}{q_k(q_{k+1}+q_k)}
  <\left|x-\frac{p_k}{q_k}\right|
  <\frac{1}{q_kq_{k+1}}.
\end{align}
Taking logarithms and using $\mu_{\mathrm{irr}}(x)\ge2$ gives
\eqref{eq:irr-denominators}.

If $x$ is of bounded type, then \eqref{pq} implies $q_{k+1}\ll_x q_k$,
and thus \eqref{eq:irr-denominators} yields $\mu_{\irr}(x)=2$.
\end{proof}

\subsection{The invariant and exceptional sets}\label{SSinvariant}

By \eqref{b}, the piecewise affine map $f$ in \eqref{f} has a single
discontinuity at
\begin{align}
  x_*:=\frac{1-b}{a}\in(0,1).
\end{align}
Following \cite[Section~2.1]{JO}, define the two one-sided maps on $[0,1]$
by
\begin{align*}
  f_-(x):=
  \begin{cases}
    ax+b, & 0\le x<x_*,\\
    ax+b-1, & x_*\le x\le1,
  \end{cases}
  \qquad
  f_+(x):=
  \begin{cases}
    ax+b, & 0\le x\le x_*,\\
    ax+b-1, & x_*<x\le1.
  \end{cases}
\end{align*}
Thus $f_-(x_*)=0$ and $f_+(x_*)=1$, and the maps agree elsewhere.
We write $f_\pm(x):=\{f_-(x),f_+(x)\}$ for the multivalued map.

A set $K\subseteq[0,1]$ is \emph{invariant} if $f_\pm(K)=K$.  The maximal
compact invariant set is nonempty and is given by
\cite[Section~2.3]{JO}
\begin{align}\label{gLpm}
  \Lpm=\Lpm(a,b):=\bigcap_{n\ge0}f_\pm^n([0,1]).
\end{align}
For the rotation number $\rho=\rho(a,b)\in(0,1)$ defined in the
introduction, see \cite{BugeaudConze99,LN18} and, for the multivalued
map, \cite[Lemma~2.13 and Theorem~2.14]{JO}.
For rational $\rho$, all orbits converge to the same periodic cycle
\cite[Theorem~7.4]{JO}.
For irrational $\rho$, the set $\Lpm$ is a Cantor set and is the
$\omega$-limit set of every orbit \cite[Theorem~8.2 and Remark~8.4]{JO}.
We call $\Lpm$ the \emph{attractor} in this case.

For fixed $a\in(0,1)$, the \emph{exceptional parameter set} is
\begin{equation}\label{Ea}
  \Ea:=\{b\in(1-a,1):\rho(a,b)\notin\Q\}.
\end{equation}
Define the parameter map $g_a:[0,1]\to[0,1]$ by
\begin{align}\label{eq:ga-def}
  g_a(\rho)=b_-(a,\rho):=
  (1-a)^2\sum_{j\ge0}a^j\lceil(j+1)\rho\rceil.
\end{align}
The function $g_a$ is strictly increasing and left-continuous, with
a positive jump at every rational point of $(0,1)$.
By \cite[Theorem~5.5]{JO} (see also \cite{Bugeaud93,BugeaudConze99}),
the rotation-number function $b\mapsto\rho(a,b)$ is a continuous
devil's staircase.  It takes each rational value in $(0,1)$ on an
interval and each irrational value at a single point.  On $(0,1)$,
$g_a$ is its left-continuous generalized inverse, selecting the left
endpoint of each rational plateau.  In particular, for $\rho\in\Irr$
we have $\rho(a,b)=\rho$ if and only if $b=g_a(\rho)$.  Thus
\begin{equation}\label{Eag}
  \Ea=g_a(\Irr),
\end{equation}
and the restriction of $g_a$ to $\Irr$ is the inverse of the
rotation-number function restricted to $\Ea$.

Now fix an irrational $\rho$ and put $b=g_a(\rho)$.  For the coding
map $\phi_\rho:[0,1]\to[0,1]$ we use Coutinho's formula
\cite{Coutinho99}, written in \cite[equation~(37)]{JO} as
\begin{equation}\label{phirho}
  \phi_\rho(x):=\frac{b}{1-a}
  +(1-a)\sum_{j=0}^\infty a^j\floor{x-(j+1)\rho}.
\end{equation}
This function is strictly increasing and right-continuous
\cite[Lemma~5.1]{JO}.  Substituting \eqref{eq:ga-def} for $b$ gives
$\phi_\rho(0)=0$ and $\phi_\rho(1)=1$.
Laurent and Nogueira~\cite{LN21} give corresponding formulas for
two-interval maps with different slopes.
By \cite[Theorem~8.2]{JO}, $\Lpm=\overline{\phi_\rho([0,1])}$,
and the points of $\Lpm$ omitted by $\phi_\rho$ are the left endpoints
of its jump intervals.  More precisely, $\phi_\rho$ has jumps at
\begin{align}\label{ju1}
  x_i:=\{i\rho\},\qquad i\ge1.
\end{align}
Write
\begin{align}\label{ju2}
  \xi_i:=\phi_\rho(x_i-),\qquad \eta_i:=\phi_\rho(x_i)
\end{align}
for the endpoints of the corresponding jump intervals.  Then
\begin{align}\label{ju3}
  \Lpm=[0,1]\setminus\bigcup_{i\ge1}(\xi_i,\eta_i),
\end{align}
where the intervals $(\xi_i,\eta_i)$ are disjoint and,
by \eqref{phirho},
\begin{equation}\label{eq:gap-length}
  \eta_i-\xi_i=(1-a)a^{i-1},\qquad i\ge1.
\end{equation}

The coding identity \cite[Lemma~5.2 and Section~8]{JO} is
\begin{align}
  f_-(\phi_\rho(x))=\phi_\rho(\frax{x+\rho}),
  \qquad x\in[0,1).
\end{align}
Hence the probability measure
\begin{align}\label{mu}
  \mu:=(\phi_\rho)_*(\Leb\!\restriction_{[0,1]})
\end{align}
is supported on $\Lpm$ and invariant under $f_-$
\cite[Section~9]{JO}.
Since $\phi_\rho$ is injective, $\mu$ has no atoms.  Thus $\mu$ is
also invariant under $f_+$, as the two maps differ only at $x_*$.

\section{Main results}\label{sec:main-results}

Since $h_\beta(t)$ is comparable near zero to $|\log t|^{-\beta}$, the
results of \cite[Theorems~6.1 and~6.3]{JO} give, for every irrational $\rho$,
\begin{align}
  \dimH \Lpm=0,
  \qquad
  \Hb_{h_1}(\Lpm)<\infty,
\end{align}
and, for every fixed $a\in(0,1)$,
\begin{align}\label{HE0}
    \dimH \Ea=0,
  \qquad
  \Hb_{h_2}(\Ea)<\infty,
  \qquad
  \Hb_{h_1}(\Ea)>0.
\end{align}

\begin{theorem}\label{thm:phase}
Let $0<a<1$ and $b\in(1-a,1)$, and assume that
$\rho=\rho(a,b)$ is irrational.  
Denote the convergents of $\rho$ by $p_k/q_k$, and 
define the left-continuous step gauge $h_{a,\rho}$ on $(0,a^{q_1}]$ by
\begin{align}\label{tph1}
  h_{a,\rho}(t):=q_k^{-1}
  \qquad\text{when } a^{q_{k+1}}<t\le a^{q_k},\quad k\ge1;
\end{align}
in particular, $h_{a,\rho}(a^{q_k})=q_k^{-1}$ for $k\ge1$.  
Then
\begin{align}\label{tph2}
  0<\Hb_{h_{a,\rho}}(\Lpm)<\infty.
\end{align}

There is also a continuous doubling gauge $\widehat h_{a,\rho}$ such that
\begin{align}\label{tph3}
  0<\Hb_{\widehat h_{a,\rho}}(\Lpm)<\infty.
\end{align}
It can be chosen with $\widehat h_{a,\rho}(a^n)=r_n$ for $n\ge0$,
where $r_n$ is the largest gap in the partition of $[0,1]$ 
given by the points
$\{\{m\rho\}:1\le m\le n\}$.

Furthermore, if $\rho$ is of bounded type, then $h_{a,\rho}(t)\asymp\hh_{a,\rho}(t)\asymp h_1(t)$ and
\begin{align}\label{tph4}
  0<\Hb_{h_1}(\Lpm)<\infty.
\end{align}
In particular, then $\dimlog(\Lpm)=1$.

For any Hausdorff gauge $h$ such that $0<\Hb_h(\Lpm)<\infty$,
\begin{align}
  \Hb_h(E)=\Hb_h(\Lpm)\,\mu(E)
  \qquad\text{for every Borel set }E\subseteq\Lpm,  
\end{align}
where $\mu$ is the invariant probability measure in \eqref{mu}.
\end{theorem}

The bounded-type condition is also necessary for positive $h_1$-measure.

\begin{theorem}\label{thm:ph-critical}
Let $0<a<1$ and $b\in(1-a,1)$, and assume that $\rho=\rho(a,b)$ is
irrational.  Then 
\begin{align}
  \begin{cases}
  0<\Hb_{h_1}(\Lpm)<\infty, & \text{if $\rho$ is of bounded type},
\\
  \Hb_{h_1}(\Lpm)=0, & \text{ otherwise}.
  \end{cases}
\end{align}
\end{theorem}
In particular, $\Hb_{h_1}(\Lpm)<\infty$ for any irrational $\rho$, 
as already proved in \cite[Theorem 6.3]{JO},
and consequently $\dimlog(\Lpm)\le1$.
When $\rho$ is of bounded type we can compare the measure of any
$E\subseteq[0,1]$ with that of its image under the coding map
$\phi_\rho$.  Taking $E=[0,1]$ and $u(t)=t$ in the following theorem
recovers \eqref{tph4}.

\begin{theorem}\label{thm:ph-transfer}
Let $0<a<1$ and $b\in(1-a,1)$, and assume that $\rho=\rho(a,b)$
is irrational and
of bounded type.  For every doubling Hausdorff gauge
$u$, put
\begin{align}\label{pt1}
  \widetilde u(t):=u\bigl(h_1(t)\bigr),\qquad 0<t\le1.
\end{align}
There is a constant $C_{a,\rho,u}\ge1$ such that, for every set
$E\subseteq[0,1]$,
\begin{align}\label{pt2}
  C_{a,\rho,u}^{-1}\Hb_u(E)
  \le \Hb_{\widetilde u}\bigl(\phi_\rho(E)\bigr)
  \le C_{a,\rho,u}\Hb_u(E).
\end{align}

In particular, taking $u(t)=t^s$, for every $s>0$ there is a constant
$C_{a,\rho,s}\ge1$ such that, for every set $E\subseteq[0,1]$,
\begin{align}\label{pt3}
  C_{a,\rho,s}^{-1}\Hb^s(E)
  \le \Hb_{h_s}\bigl(\phi_\rho(E)\bigr)
  \le C_{a,\rho,s}\Hb^s(E).
\end{align}
Consequently, 
\begin{align}
  \label{pt5}
\dimlog\phi_\rho(E)=\dimH (E)
.\end{align}
Equivalently, 
if $d=\dimH(E)$, then
\begin{align}\label{pt4}
  \Hb_{h_\beta}\bigl(\phi_\rho(E)\bigr)=\infty
  \quad(0<\beta<d),
  \qquad
  \Hb_{h_\beta}\bigl(\phi_\rho(E)\bigr)=0
  \quad(\beta>d).
\end{align}
\end{theorem}

The dimension formula \eqref{pt5} holds for every $\rho$ of
irrationality exponent $2$.

\begin{theorem}\label{thm:ph-dimension}
Let $0<a<1$ and $b\in(1-a,1)$, and assume that $\rho=\rho(a,b)$
has irrationality exponent $2$.  For every set $E\subseteq[0,1]$,
\begin{equation}\label{eq:ph-dimension}
  \dimlog\phi_\rho(E)=\dimH E.
\end{equation}
In particular, $\dimlog\Lpm=1$.
\end{theorem}

\begin{theorem}\label{thm:ph-exps}
Let $0<a<1$ and $b\in(1-a,1)$, and assume that $\rho=\rho(a,b)$ is
irrational.  If\/ 
$\tau:=\mu_{\mathrm{irr}}(\rho)$, then
\begin{equation}\label{eq:ph-exp-bounds}
  \frac{1}{\tau-1}\le\dimlog\Lpm
  \le\frac{1}{\sqrt{\tau-1}}.
\end{equation}
In particular, 
if $\rho$ is a Liouville number, then
\begin{equation}\label{eq:ph-liouville}
\dimlog\Lpm=0.  
\end{equation}
\end{theorem}

\begin{remark}\label{rem:ph-typical}
Although \refT{thm:ph-dimension} extends \eqref{pt5} 
in Theorem~\ref{thm:ph-transfer} to certain $\rho$ with unbounded partial
quotients, 
the bounded-type hypothesis in Theorem~\ref{thm:ph-transfer} is necessary
for the measure comparison in \eqref{pt2} and \eqref{pt3}.
Indeed, if $\rho$ is not of bounded type,
then \refT{thm:ph-critical} shows that \eqref{pt3} cannot 
hold for the choice $E=[0,1]$ and $s=1$.

Since the set $J_2$ has full Lebesgue measure
and the set of $\rho$ of bounded type has Lebesgue measure zero
\cite[Theorems 198 and 196]{HardyW},
for Lebesgue-almost every rotation number $\rho$ we thus have,
by \refTs{thm:ph-critical} and \ref{thm:ph-dimension},
\begin{align}
  \dimlog\Lpm=1
\qquad \text{and}\qquad
\Hb_{h_1}(\Lpm)=0.
\end{align}

For a finite irrationality exponent $\tau>2$,
Theorem~\ref{thm:ph-exps} leaves a gap between the lower and
upper bounds for the logarithmic dimension of the attractor.
It would be interesting to determine which values in this interval that occur
for a given $\tau$.
\end{remark}

We now keep $a$ fixed and let the rotation number vary.  To find the
$h_\beta$-measure of a set of parameters $b=g_a(\rho)$, we measure the
corresponding set of rotation numbers in the Farey metric of
Section~\ref{subsec:Farey}.

\begin{theorem}\label{thm:fa-transfer}
Fix $a\in(0,1)$ and put $\lambda_a:=\log(1/a)$.  For every $E\subseteq\Irr$ and every $\beta>0$,
\begin{equation}\label{eq:fa-transfer}
 \Hb_{h_\beta}(g_a(E))
       =\lambda_a^{-\beta}\Hb^\beta_{\mathrm F}(E).
\end{equation}
In particular,
\begin{equation}\label{eq:fa-tr2}
\dimlog(g_a(E))
       =\dimF(E).
\end{equation}

For every doubling gauge $u$, we also have
\begin{align}\label{eq:fa-tr3}
 \Hb_{u\circ h_1}(g_a(E))\asymp_{a,u}\Hb^{\mathrm F}_{u}(E).
\end{align}
\end{theorem}

For comparison with Euclidean Hausdorff measures, we use finite-alphabet
continued-fraction classes.  For a nonempty finite set $A\subset\N$, let
\begin{align}\label{CF}
  \CF_A:=\{[0;a_1,a_2,\dots]: a_n\in A\text{ for all }n\ge1\};
\end{align}
note that every element of $\CF_A$ is irrational, and that $\CF_A$ is a
compact subset of $\Irr$ since it is the image of 
$A^\infty$ under the map $(a_1,a_2,\dots)\mapsto[0;a_1,a_2,\dots]$,
which is continuous for the product topology.
The case $|A|=1$ is trivial, since then $\CF_A$ is a singleton; we thus
assume throughout that $2\le|A|<\infty$.

\begin{theorem}\label{thm:parameter-transfer}
Fix $a\in(0,1)$ and let $A\subset\N$ 
with $2\le|A|<\infty$.
For a
doubling Hausdorff gauge $u$, put
\begin{align}\label{nova1}
  \widetilde u(t):=u\bigl(h_2(t)\bigr),\qquad 0<t\le1.
\end{align}
Then there is a constant $C_{a,A,u}\ge1$ such that, 
for every set $E\subseteq\CF_A$,
\begin{align}\label{nova2}
  C_{a,A,u}^{-1}\Hb_u(E)
  \le \Hb_{\widetilde u}\bigl(g_a(E)\bigr)
  \le C_{a,A,u}\Hb_u(E).
\end{align}

In particular, taking $u(t)=t^s$, for every $s>0$ there is a constant
$C_{a,A,s}\ge1$ such that,
for every set $E\subseteq\CF_A$,
\begin{align}\label{nova3}
  C_{a,A,s}^{-1}\Hb^s(E)
  \le \Hb_{h_{2s}}\bigl(g_a(E)\bigr)
  \le C_{a,A,s}\Hb^s(E).
\end{align}
Consequently, 
\begin{align}\label{nova4}
  \dimlog g_a(E)=2\dimH E,
\qquad
E\subseteq\CF_A.
\end{align}
\end{theorem}

For $|A|\ge2$, the set $\CF_A$ has positive and finite Hausdorff measure
at its dimension (see \cite[Lemma~3.14]{MauldinUrbanski96} and
Lemma~\ref{lem:gibbs} below), giving the following corollary.

\begin{corollary}\label{cor:exact}
Fix $a\in(0,1)$ and a finite alphabet $A\subset\N$ with $|A|\ge2$, and let
$s_A=\dimH(\CF_A)$.  Then
$\dimlog g_a(\CF_A)=2 s_A$ and
\begin{align}
  0<\Hb_{h_{2s_A}}\bigl(g_a(\CF_A)\bigr)<\infty.
\end{align}
\end{corollary}

\begin{theorem}\label{thm:exceptional}
For every fixed $a\in(0,1)$, 
we have $\dimlog(\Ea)=2$ and
\begin{align}\label{sc1}
  \Hb_{h_\beta}(\Ea)=
  \begin{cases}
    \infty,&0<\beta<2,\\
    0,&\beta\ge2.
  \end{cases}
\end{align}
\end{theorem}

In the notation of Kwon~\cite[Section~3]{Kwon15}, we have
$\Ea=(a^{-1}-1)\widetilde E_{1/a}$ by summation by parts in
\eqref{eq:ga-def}.  
Since $h_\beta(ct)\sim h_\beta(t)$ as $t\downarrow0$ for
every $c>0$, we thus have 
$\Hb_{h_\beta}(\Ea)=\Hb_{h_\beta}(\widetilde E_{1/a})$
for every $\beta>0$.
Kwon \cite{Kwon15} proved (for his $\widetilde E_{1/a}$)
the case $\beta>2$ of \eqref{sc1} and asked for a gauge giving
$\widetilde E_{1/a}$ positive and finite measure;
\eqref{sc1} shows that no $h_\beta$ has this property.

Recall that $g_a(J_\tau)$ consists of the parameters $b$ for which
$\rho(a,b)$ has irrationality exponent $\tau$.  When $\tau=2$, the
dimension formula \eqref{nova4} applies to every $E\subseteq J_2$,
including sets on which the partial quotients are unbounded.

\begin{theorem}\label{thm:dim-doubling}
Fix $a\in(0,1)$.  For every $E\subseteq J_2$,
\begin{equation}\label{eq:dim-doubling}
 \dimlog g_a(E)=2\dimH E.
\end{equation}
\end{theorem}

\begin{theorem}\label{thm:irr-spectrum}
For $2\le\tau\le\infty$ and every $0<a<1$,
\begin{equation}\label{eq:irr-spectrum}
 \dimlog g_a(J_\tau)=\frac{2}{\tau-1}.
\end{equation}
Equivalently, $\Hb_{h_\beta}(g_a(J_\tau))$ is infinite when
$0<\beta<2/(\tau-1)$ and zero when $\beta>2/(\tau-1)$.

Furthermore,
for $2\le\tau<\infty$, put 
$t=\dimlog g_a(J_\tau)=2/(\tau-1)$.  
Then the restriction of
$\Hb_{h_t}$ to $g_a(J_\tau)$ is zero if $\tau=2$ and
non-$\sigma$-finite if $\tau>2$.
\end{theorem}

Theorems~\ref{thm:ph-transfer} and~\ref{thm:parameter-transfer}
compare the two images of the same set as follows.
Fix $a\in(0,1)$, a bounded-type rotation number $\rho$, and a nonempty
finite alphabet $A\subset\N$, and take $b=g_a(\rho)$ in the definition
of $\phi_\rho$.  For every $E\subseteq\CF_A$ and every doubling gauge $u$,
\begin{align}
  \Hb_{u\circ h_1}\bigl(\phi_\rho(E)\bigr)
  \asymp_{a,\rho,u}\Hb_u(E)
  \asymp_{a,A,u}\Hb_{u\circ h_2}\bigl(g_a(E)\bigr).
\end{align}
In particular, if $d=\dimH E$, then the two images have logarithmic
dimensions $d$ and $2d$, respectively.
The dimension conclusions remain valid under the weaker hypotheses
$\rho\in J_2$ and $E\subseteq J_2$, by
Theorems~\ref{thm:ph-dimension} and~\ref{thm:dim-doubling}:
\begin{align}
  \dimlog\phi_\rho(E)=\dimH E,
  \qquad
  \dimlog g_a(E)=2\dimH E.
\end{align}

\section{The phase-space Cantor set}\label{sec:phase}

\subsection{Components, masses and crossing estimates}

Throughout this section $\rho=\rho(a,b)$ is irrational, 
with convergents $p_k/q_k$,
and $\mu$ is the
invariant probability measure \eqref{mu} on $\Lpm$.
For $n\ge0$ let,
recalling \eqref{ju1}--\eqref{ju2},
\begin{align}\label{Fn}
  F_n:=[0,1]\setminus\bigcup_{i=1}^n(\xi_i,\eta_i),
\end{align}
noting that $\Lpm=\bigcap_{n\ge0} F_n$ by \eqref{ju3}; let also
\begin{align}\label{Pn}
  P_n:=\bigl\{\{m\rho\}:1\le m\le n\bigr\}\cup\set{0,1}\subset\oi.
\end{align}
We call the $n+1$ open intervals between consecutive points of $P_n$
the \emph{gaps} of $P_n$.
Let $r_n$ be the length of the largest gap.
For the next lemma, cf.\ \cite[proof of Theorem~6.3 and (100)]{JO}.

\begin{lemma}\label{lem:Fn}
For every $n\ge0$, the set $F_n$ consists of $n+1$ disjoint
nondegenerate closed intervals and has total length $|F_n|=a^n$.
\end{lemma}

\begin{proof}
Removing the first $n$ jump intervals leaves $n+1$ closed intervals.
They are nondegenerate because $\phirho$ is strictly increasing.
Their total length is
\begin{align}
  |F_n|=1-\sum_{i=1}^n (\eta_i-\xi_i)
  =1-(1-a)\sum_{i=0}^{n-1}a^i
  =a^n,
\end{align}
by \eqref{eq:gap-length}.
\end{proof}

\begin{lemma}\label{lem:components}
The coding map $\phi_\rho$ defines 
an order-preserving bijection between the gaps of $P_n$ and the
connected components of $F_n$, such that if the component $U$ corresponds to
the gap 
$G$, then $\phirho(G)\subset U$ and
\begin{align}
  \mu(U)=|G|\le r_n.
\end{align}
\end{lemma}

\begin{proof}
The coding map $\phi_\rho$ jumps across $(\xi_i,\eta_i)$ at $\{i\rho\}$.
Monotonicity of $\phi_\rho$ preserves the order, 
giving the claimed correspondence
between gaps and components.  Since $\phirho^{-1}(U)$ differs from $G$
by at most its endpoints, \eqref{mu} gives
\begin{align}
  \mu(U)=\Leb(\phirho^{-1}(U))=|G|.
\end{align}
The bound by $r_n$ follows from its definition.
\end{proof}

\begin{lemma}\label{lem:crossing}
Set
\begin{align}
  C_a:=1+\Bigl\lfloor\frac{a}{1-a}\Bigr\rfloor.
\end{align}
For $n\ge0$, if $J\subset[0,1]$ is an interval with $|J|\le a^n$,
then $J$ meets at most $C_a$ connected
components of $F_n$.
\end{lemma}

\begin{proof}
The case $n=0$ is immediate.  For $n\ge1$, any two distinct components
of $F_n$ are separated by one of the first $n$ removed gaps, and each
such gap has length at least $(1-a)a^{n-1}$ by \eqref{eq:gap-length}.  If $J$ meets $k$ components
of $F_n$, it must cross at least $k-1$ such gaps, and  therefore
\begin{align}
  |J|\ge (k-1)(1-a)a^{n-1}.
\end{align}
If $|J|\le a^n$, this gives $k-1\le a/(1-a)$, hence $k\le C_a$.
\end{proof}

\begin{lemma}\label{lem:gap-refinement}
For every $n\ge0$,
\begin{align}
  \frac12r_n\le r_{n+1}\le r_n.
\end{align}
\end{lemma}

\begin{proof}
The new point in $P_{n+1}$ splits one gap into two.  If it splits a largest gap,
then one of the two parts has length at least $r_n/2$; otherwise a gap of
length $r_n$ remains.  No gap increases in length.
\end{proof}

\begin{lemma}\label{lem:three-gap}
Let $p_k/q_k$ be the convergents of an irrational $\rho\in(0,1)$.
The maximal gap lengths $r_n$ in \eqref{Pn} satisfy
\begin{align}\label{cf0}
  \frac{1}{2q_k}\le r_{q_k}\le \frac{2}{q_k}\qquad (k\ge2).
\end{align}
\end{lemma}

\begin{proof}
Identify $0$ and $1$ and regard $P_n$ as the orbit segment
$\{0,\rho,\dots,n\rho\}$ in $\bbT=\bbR/\bbZ$.  The gap lengths are
unchanged.  The continued-fraction form of the
three-gap theorem shows that, when $n=q_k$
($k\ge1$), 
the only gap lengths that can
occur are $\gd_k$, $\gd_{k-1}$ and $\gd_k+\gd_{k-1}$, where
\begin{align}\label{cf1}
  \gd_k:=|q_k\rho-p_k|,
\end{align}
and the sum may be absent.  
See \cite[Sections~1 and~5]{Sos} and \cite{Slater}.
Moreover, for $k\ge2$ we have  $\gd_{k}<\gd_{k-1}$ 
\cite[Theorem 182]{HardyW}, and it follows that
\begin{align}\label{cf2}
  r_{q_k} \le \gd_k+\gd_{k-1} \le 2\gd_{k-1}.
\end{align}

For every $k\ge0$, the standard continued-fraction estimates
\cite[Sections~10.7--10.9, especially Theorems~163 and~171]{HardyW} give
\begin{align}\label{cf3}
\frac{1}{q_{k+1}+q_k}=
\frac{1}{(a_{k+1}+1)q_{k}+q_{k-1}}
<  
|q_k\rho-p_k| < \frac{1}{a_{k+1}q_{k}+q_{k-1}} = \frac{1}{q_{k+1}}.
\end{align}
Applying \eqref{cf3} with index $k-1$ gives $\gd_{k-1}<q_k^{-1}$,
which 
together with \eqref{cf2}
proves the upper bound in \eqref{cf0}.  For the lower bound, the
$q_k+1$ gaps have total length $1$, so
\begin{align}
  r_{q_k}\ge\frac{1}{q_k+1}\ge\frac{1}{2q_k}.
\end{align}
\end{proof}

Let $\chr_n$ be the length of the smallest gap in $P_n$.
\begin{lemma}\label{lem:rn2}
If $\rho$ is of bounded type, then there are constants $d_\rho,D_\rho>0$
such that, for every $n\ge1$, the smallest and largest gaps in $P_n$
are estimated by
\begin{align}\label{nt2}
\frac{d_\rho}{n}
\le \chr_n
\le    r_n\le \frac{D_\rho}{n}.
\end{align}
\end{lemma}

\begin{proof}
The maximal gap length $r_n$ is non-increasing.  If
$q_k\le n<q_{k+1}$ with $k\ge2$, then
Lemma~\ref{lem:three-gap} and the bounded-type assumption give
\begin{align}
  r_n\le r_{q_k}\le\frac{2}{q_k}\ll_\rho\frac1n,
\end{align}
since $q_{k+1}\ll_\rho q_k$ by \eqref{pq}.  Enlarging the constant covers
the finitely many $n<q_2$.

To estimate the minimal gap length $\chr_n$, put $M=\sup_j a_j<\infty$ and
choose 
the first convergent denominator $q_k>2n$.  
Then $q_{k-1}\le 2n$ and 
the recurrence \eqref{pq}
gives $q_k\le2(M+1)n$.  If $1\le m\le n$ and $\ell\in\bbZ$, then
$mp_k-\ell q_k$ is a nonzero integer, since $p_k$ and $q_k$ are coprime
and $m<q_k$.  By \eqref{cf3},
\begin{align}
  1\le |mp_k-\ell q_k|
  \le q_k|m\rho-\ell|+m|q_k\rho-p_k|
  <q_k|m\rho-\ell|+\frac12.
\end{align}
Thus $|m\rho-\ell|>1/(2q_k)\ge1/(4(M+1)n)$.
Differences between points of $P_n$, except for the pair $0,1$, have
this form up to sign.  The assertion follows with
$d_\rho=1/(4(M+1))$.
\end{proof}

\subsection{Adapted gauges}

\begin{proof}[Proof of Theorem~\ref{thm:phase}]
Let $J\subseteq[0,1]$ be an interval with $0<|J|\le a^{q_2}$, and
choose $k\ge2$ so that $a^{q_{k+1}}<|J|\le a^{q_k}$.
Lemma~\ref{lem:crossing} shows that $J$ meets at most $C_a$ components
of $F_{q_k}$.  By Lemmas~\ref{lem:components}
and~\ref{lem:three-gap},
\begin{align}\label{nt1}
  \mu(J)\le C_a r_{q_k}\le 2C_a q_k^{-1}
  =2C_a h_{a,\rho}(|J|).
\end{align}
This estimate also holds for singletons because $\mu$ has no atoms.
For the lower bound in \eqref{tph2},
we use the mass distribution principle,
i.e., we
sum \eqref{nt1} over an interval cover of $\Lpm$
and then take the infimum over covers with mesh $<\gd$ and let
$\gd\downto0$ as in \eqref{Hb}, which gives
\begin{align}\label{nt91}
  \Hb_{h_{a,\rho}}(\Lpm)\ge
(2C_a)^{-1}\mu(\Lpm)
=(2C_a)^{-1}>0.
\end{align}

For the upper bound, cover $\Lpm$ by the $q_k+1$ components of
$F_{q_k}$, 
which all have diameters at most $a^{q_k}$ by \refL{lem:Fn}.  Then
\begin{align}\label{nt92}
  \Hb_{h_{a,\rho}}^{a^{q_k}}(\Lpm)
  \le(q_k+1)h_{a,\rho}(a^{q_k})
  =\frac{q_k+1}{q_k}.
\end{align}
Letting $k\to\infty$ yields
$\Hb_{h_{a,\rho}}(\Lpm)\le1$, which together with \eqref{nt91} proves
\eqref{tph2}.

For a continuous doubling gauge, write,
for $0<t\le 1$,
\begin{align}\label{nt93}
  s:=\frac{\log t}{\log a},\qquad n:=\lfloor s\rfloor,
  \qquad\theta:=\frax{s}=s-n,
\end{align}
and define
\begin{equation}\label{eq:cont-gauge}
  \widehat h_{a,\rho}(t):=(1-\theta)r_n+\theta r_{n+1}.
\end{equation}
This function is continuous, and non-decreasing in $t\in(0,1]$
by \refL{lem:gap-refinement}.
Density of the
irrational rotation orbit 
$\set{\frax{n\rho}:n\ge1}$
(or \refL{lem:three-gap})
gives $r_n\to0$ as \ntoo, so $\hh_{a,\rho}$ is a Hausdorff gauge.
By Lemma~\ref{lem:gap-refinement},
\begin{equation}\label{eq:cont-comparison}
  \tfrac12r_n\le\widehat h_{a,\rho}(t)\le r_n
  \qquad \text{when\quad} a^{n+1}\le t\le a^n.
\end{equation}
Put $M_a=\lceil\log2/\log(1/a)\rceil$.  For $0<t\le1/2$, the
integers
\begin{align}
  n=\left\lfloor\frac{\log t}{\log a}\right\rfloor,
  \qquad
  m=\left\lfloor\frac{\log(2t)}{\log a}\right\rfloor
\end{align}
satisfy $0\le n-m\le M_a$.  Repeated use of
Lemma~\ref{lem:gap-refinement} gives $r_m\le2^{n-m}r_n$, and thus
\begin{align}
  \widehat h_{a,\rho}(2t)\le r_m
  \le2^{M_a}r_n
  \le2^{M_a+1}\widehat h_{a,\rho}(t).
\end{align}
The gauge is therefore doubling.
If $a^{n+1}<|J|\le a^n$, Lemmas~\ref{lem:crossing}
and~\ref{lem:components} give,
similarly to \eqref{nt1} but now using \eqref{eq:cont-comparison},
\begin{align}
  \mu(J)\le C_a r_n\le2C_a\widehat h_{a,\rho}(|J|).
\end{align}
The same covering argument as for \eqref{nt91} gives
$\Hb_{\hh_{a,\rho}}(\Lpm)\ge(2C_a)^{-1}>0$.
For finiteness, the cover by the components of $F_{q_k}$ gives,
using \refLs{lem:Fn} and \ref{lem:three-gap} together with
\eqref{eq:cont-gauge}, 
\begin{align}
  \Hb_{\widehat h_{a,\rho}}^{a^{q_k}}(\Lpm)
  \le(q_k+1)\hh_{a,\rho}(a^{q_k})
  =(q_k+1)r_{q_k}\le2\frac{q_k+1}{q_k}.
\end{align}
Let $k\to\infty$ and conclude
$\Hb_{\hh_{a,\rho}}(\Lpm)\le2$, and thus \eqref{tph3}.

If $\rho$ is of bounded type,
then $q_{k+1}\asymp q_k$.  Hence $L(t)\asymp_{a,\rho}q_k$ on
$a^{q_{k+1}}<t\le a^{q_k}$, so $h_{a,\rho}\asymp_{a,\rho}h_1$.
Similarly, if $a^{n+1}<t\le a^n$ with $n\ge1$, then
\eqref{nt2} and \eqref{eq:cont-comparison} imply that
$\hh_{a,\rho}(t)\asymp_\rho n^{-1}\asymp_a h_1(t)$.
Thus \eqref{tph2} implies \eqref{tph4},
which in turn implies $\dimlog(\Lpm)=1$ by \refC{cor:dim}.

Now suppose $0<\Hb_h(\Lpm)<\infty$, and let $\nu$ be the restriction
of $\Hb_h$ to $\Lpm$.  Since $f_\pm(\Lpm)=\Lpm$, the image
$f_-(\Lpm)$ contains all of $\Lpm$ except possibly the point $1$.
For a Borel set $E\subseteq\Lpm$, split $f_-^{-1}(E)\cap\Lpm$ at
the discontinuity of $f_-$.  Each branch is a contraction, so the
$\Hb_h$-measure of its image is at most that of the corresponding
piece.  Since singletons have measure zero, $\nu(E)\le(f_-)_*\nu(E)$.
Since $E\subseteq\Lpm$ is arbitrary, and the
two finite measures $\nu$ and $(f_-)_*\nu$
have the same total mass, these measures are equal. In other words, $\nu$ is
$f_-$-invariant.
By \cite[Theorem~9.3]{JO}, $\mu$ is the unique $f_-$-invariant
probability measure, giving $\nu=\Hb_h(\Lpm)\,\mu$.
\end{proof}

\begin{example}[The golden-mean rotation]\label{ex:golden-mean}
Fix $a\in(0,1)$, take $\rho=(\sqrt5-1)/2=[0;1,1,\ldots]$, and put
$b=g_a(\rho)$.  The convergent denominators are $q_k=F_{k+1}$, where
$F_{k+1}$ are the Fibonacci numbers
(with $F_1=F_2=1$).
Since $\rho$ is of bounded type (in fact, all partial quotients are 1),
Theorem~\ref{thm:phase} gives
$h_{a,\rho}(t)\asymp_a h_1(t)$ and
\begin{align}
 0<\Hb_{h_1}(\Lpm)<\infty
,\qquad
\dimlog(\Lpm)=1.
\end{align}
Lemma~\ref{lem:gauge-comparison} gives $\Hb_{h_\beta}(\Lpm)=\infty$ for
$0<\beta<1$ and $\Hb_{h_\beta}(\Lpm)=0$ for $\beta>1$.
\end{example}

\subsection{A cover using successive convergent scales}
Recall that we assume that $\rho=\rho(a,b)$ is irrational, with convergents
$p_k/q_k$.

\begin{lemma}\label{lem:ph-two-scale}
Let $q=q_k$ and $Q=q_{k+1}$, for some $k\ge2$.  For every integer
$q\le n<Q$, the attractor $\Lpm$ has a cover consisting of $q+1$ intervals
of diameter at most $a^n$ and $n-q$ intervals of diameter at most
$a^{Q-1}$.  Thus, for every Hausdorff gauge $h$,
\begin{equation}\label{eq:ph-two-scale-gauge}
  \Hb_h^{a^n}(\Lpm)
  \le(q+1)h(a^n)+(n-q)h(a^{Q-1}).
\end{equation}
In particular, for every $\beta>0$,
\begin{equation}\label{eq:ph-two-scale-power}
  \Hb_{h_\beta}^{a^n}(\Lpm)
  \ll_{a,\beta}\frac{q}{n^\beta}+\frac{n}{Q^\beta}.
\end{equation}

Consequently, for every $\gb>0$,
\begin{align}\label{ce0}
  \Hb_{h_\beta}^{a^q}(\Lpm)
\ll_{a,\beta}\left(\frac{q}{Q^{\beta^2}}\right)^{1/(1+\beta)}
.\end{align}
\end{lemma}

\begin{proof}
Write $\delta_k=|q\rho-p_k|=\|q\rho\|$.  The best-approximation property of convergents
gives
\begin{equation}\label{eq:best-approx}
  \|m\rho\|\ge\delta_k\qquad(1\le m<Q);
\end{equation}
this is implicit in the proof of \cite[Theorem 182]{HardyW},
but for completeness we give a direct proof.
Note that the vectors
$(p_k,q)$ and $(p_{k+1},Q)$ form a basis of $\bbZ^2$, since their
determinant is $\pm1$.  Given $1\le m<Q$ and $\ell\in\bbZ$, write
\begin{align}
  (\ell,m)=r(p_k,q)+s(p_{k+1},Q),\qquad r,s\in\bbZ.
\end{align}
If $s\ne0$, the inequality $0<m=rq+sQ<Q$ forces $r$ and $s$
to have opposite signs;
in particular, $r\neq0$.  The approximation errors $q\rho-p_k$ and
$Q\rho-p_{k+1}$ also have opposite signs.  Hence
\begin{align}\label{ce1}
  |m\rho-\ell|
  =|r|\,|q\rho-p_k|+|s|\,|Q\rho-p_{k+1}|
  \ge\delta_k.
\end{align}
If $s=0$, then $r\ge1$, and \eqref{ce1} still holds.
Minimizing over $\ell$ proves~\eqref{eq:best-approx}.

Regard the points $x_m=\frax{m\rho}$ 
as points on $\bbT=\bbR/\bbZ$.
For $j=q+1,\ldots,n$, let $\cJ_j$ be the shorter open arc on
$\bbT$ with endpoints $\{(j-q)\rho\}$ and $\{j\rho\}$.  Its length is
$\delta_k<1/Q<1/2$ by \eqref{cf3}, so this arc is uniquely determined.
If another point $x_\ell=\{\ell\rho\}$, with
$0\le\ell<Q$, were in its interior, then
\begin{align}\label{ce2}
  \| (\ell-(j-q))\rho\|<\delta_k
\qquad\text{and}
  \qquad 0<|\ell-(j-q)|<Q,
\end{align}
contradicting~\eqref{eq:best-approx}.  In particular,
the arc $\cJ_j$ does not cross $0$, and so it is a gap of $P_{Q-1}$ on $[0,1]$.

Both endpoints of $\cJ_j$ already belong to $P_n$.  
The arcs $\cJ_{q+1},\dots,\cJ_n$
are distinct, so they give $n-q$ distinct gaps of $P_n$ that remain
gaps of $P_{Q-1}$.  
Lemma~\ref{lem:components} shows that these gaps correspond to
$n-q$ distinct components $\cK_{q+1},\dots,\cK_n$ of $F_n$
that  remain unchanged as components in $F_{Q-1}$,
since a component of $F_n$ is split only when a new  point
of the orbit
enters the corresponding gap, and
we have just shown that 
none of the points  $x_{n+1},\ldots,x_{Q-1}$ enters 
any of the gaps $\cJ_j$. 
Hence, these $n-q$ components of $F_n$  have diameters at most $a^{Q-1}$ by
Lemma~\ref{lem:Fn}. 
There are $n+1$ components of $F_n$ in total, leaving $q+1$ other
components, each of diameter at most $a^n$, again by Lemma~\ref{lem:Fn}. 
This proves~\eqref{eq:ph-two-scale-gauge}, since $\Lpm\subseteq F_n$.
Furthermore, recalling \eqref{LL}, $L(a^n)\asymp_a n$ and thus
$h_\gb(a^n)\asymp_{a,\gb} n^{-\gb}$;
hence
\eqref{eq:ph-two-scale-power} follows,
using
$q\ge2$ and $Q-1\ge Q/2$.

To balance the two terms in~\eqref{eq:ph-two-scale-power}, put
\begin{align}
  X=(qQ^\beta)^{1/(1+\beta)}
\qquad \text{and}\qquad
n=\lfloor X\rfloor.
\end{align}
Since $q\le X<Q$, the integer $n$ lies in $[q,Q-1]$, and
$n\asymp X$.  The estimate \eqref{eq:ph-two-scale-power} gives
\begin{align}\label{ce3}
  \Hb_{h_\beta}^{a^n}(\Lpm)
  &\ll_{a,\beta}\frac{q}{X^\beta}+\frac{X}{Q^\beta}
=2\left(\frac{q}{Q^{\beta^2}}\right)^{1/(1+\beta)}
,\end{align}
which gives \eqref{ce0}, 
noting that $a^n\le a^q$ and thus
$  \Hb_{h_\beta}^{a^q}(\Lpm)\le  \Hb_{h_\beta}^{a^n}(\Lpm)$.
\end{proof}

\begin{proof}[Proof of Theorem~\ref{thm:ph-critical}]
The bounded-type case follows from Theorem~\ref{thm:phase}.
If the partial quotients are unbounded, then
$Q/q=q_{k+1}/q_k\to\infty$ along a subsequence, by \eqref{pq}.
Take $n=\lfloor\sqrt{qQ}\rfloor$ in
\eqref{eq:ph-two-scale-power}, with $\beta=1$.  Then
\begin{align}
  \Hb_{h_1}^{a^n}(\Lpm)
  \ll_a\sqrt{\frac qQ}\longrightarrow0
\end{align}
along that subsequence;  
furthermore, $a^n\to0$ because $n\ge q\to\infty$.  Hence
$\Hb_{h_1}(\Lpm)=0$.
\end{proof}

\subsection{A bounded-type transfer principle}

\begin{lemma}\label{lem:ph-inverse}
If $\rho$ is of bounded type, then there is a constant $C_{a,\rho}>0$
such that, for all $x<y$ in $[0,1]$,
\begin{align}\label{bt1}
  |x-y|\le \frac{C_{a,\rho}}{L\bigl(\phi_\rho(y)-\phi_\rho(x)\bigr)}.  
\end{align}
Consequently, for every interval $J\subset\R$ with $0<|J|\le1$,
\begin{align}\label{bt2}
  \diam\bigl(\phi_\rho^{-1}(J)\bigr)
  \le \frac{C_{a,\rho}}{L(|J|)}.  
\end{align}
\end{lemma}

\begin{proof}
Put $d=y-x$ and, with $D_\rho$ as in Lemma~\ref{lem:rn2}, take
\begin{align}\label{bt3}
  n=\lrceil{ \frac{2D_\rho}{d}}.
\end{align}
Then $r_n\le d/2$ by \eqref{nt2}.  
Thus $(x,y)$ contains a point $x_m=\{m\rho\}$ with $m\le n$.

The jump of $\phi_\rho$ at $x_m$ gives by \eqref{eq:gap-length}, 
with $\Delta:=\phi_\rho(y)-\phi_\rho(x)$,
\begin{align}\label{bt4}
  \Delta
\ge \phi_\rho(x_m) - \phi_\rho(x_m-)
= (1-a)a^{m-1}\ge (1-a)a^{n-1}.
\end{align}
Hence
\begin{align}\label{bt5}
  \log\frac{1}{\Delta}
  \le (n-1)\log\frac1a+\log\frac{1}{1-a}.
\end{align}
Since $n-1<2D_\rho/d$ and $d\le1$, this yields
\begin{align}\label{bt6}
  L(\Delta)=1+\log\frac1\Delta\le \frac{C_{a,\rho}}{d}
\end{align}
for a suitable $C_{a,\rho}$, proving~\eqref{bt1}.

For any two distinct points $x<y$ of $\phi_\rho^{-1}(J)$, use
$\phi_\rho(y)-\phi_\rho(x)\le|J|$ in \eqref{bt1};
then take the supremum over such $x,y$.
This proves~\eqref{bt2}.
\end{proof}
 
\begin{proof}[Proof of Theorem~\ref{thm:ph-transfer}]
Fix a doubling gauge $u$, and write $\widetilde u=u\circ h_1$ near zero.
For the lower estimate in \eqref{pt2}, let $\{U_j\}$ be a cover of
$\phi_\rho(E)$ with $t_j:=\diam(U_j)\le\delta\le1$, and replace each
$U_j$ by its interval hull $J_j$.  Lemma~\ref{lem:ph-inverse} gives
\begin{align}\label{ste1}
  \diam\bigl(\phi_\rho^{-1}(J_j)\bigr)
  \le C_{a,\rho}h_1(t_j).
\end{align}
(This holds for $t_j=0$ too by the injectivity of $\phi_\rho$.)
The preimages $\phi_\rho^{-1}(J_j)$ cover $E$.  Since $u$ is doubling,
$u(C_{a,\rho}t)\ll_{a,\rho,u}u(t)$ near zero, and hence \eqref{ste1} implies,
for small $\gd$,
\begin{align}\label{ste2}
  \Hb_u^{C_{a,\rho}h_1(\delta)}(E)
\le \sum_j u\bigpar{\diam\bigl(\phi_\rho^{-1}(J_j)\bigr)}
  \ll_{a,\rho,u}\sum_j \widetilde u(t_j).
\end{align}
Taking the infimum over such covers \set{U_j} 
and then letting $\delta\downarrow0$
gives the claimed estimate
\begin{equation}\label{eq:ph-transfer-lower}
  \Hb_u(E)\ll_{a,\rho,u}\Hb_{\widetilde u}\bigl(\phi_\rho(E)\bigr).
\end{equation}

For the upper estimate in \eqref{pt2}, put
\begin{align}
  \mathcal D_\rho:=\{0,1\}\cup\bigl\{\{m\rho\}:m\ge1\bigr\}.
\end{align}
Removing $\mathcal D_\rho$ from $E$ changes neither 
$\Hb_u(E)$ nor $\Hb_{\widetilde u}\bigl(\phi_\rho(E)\bigr)$, since
the set $\mathcal D_\rho$ and its image are countable.  We therefore cover
$\phi_\rho(E\setminus\mathcal D_\rho)$.

Let $I\subseteq[0,1]$ be an interval of length $r\in(0,1)$, and set
$n=\lceil r^{-1}\rceil$.  
By the minimal gap  estimate in
Lemma~\ref{lem:rn2}, $I$ contains at most $1+r/\chr_n\le1+rn/d_\rho$ points
of $P_n$.
Since $rn\le2$, $I$ meets at most
$N_\rho:=\floor{2+2/d_\rho}$ gaps of $P_n$.
By Lemma~\ref{lem:components}, the image under $\phi_\rho$ of each such
gap lies in a component of $F_n$.  Lemma~\ref{lem:Fn} bounds the diameter
of that component by $a^n\le a^{1/r}$.
Thus $\phi_\rho(I\setminus\mathcal D_\rho)$ is covered by at most $N_\rho$
intervals of diameter at most $a^n$.  Since
\begin{align}\label{ste5}
  h_1(a^n)=\bigl(1+n\log(1/a)\bigr)^{-1}\ll_a n^{-1}\le r,
\end{align}
this gives, using  the doubling property, 
a total $\widetilde u$-cost at most
\begin{align}\label{ste6}
  N_\rho u\bigl(h_1(a^n)\bigr)\ll_{a,\rho,u}u(r).
\end{align}

Now cover $E$ by a countable family $\set{I_i}$ 
of intervals $I_i\subseteq[0,1]$ of lengths
$0<r_i\le\delta<1$ and
apply this construction to each interval $I_i$;
this yields a finite family of intervals $\set{J_{i,j}}_j$ 
covering $\phi_\rho(I_i\setminus\cD_\rho)$,
with diameters at most $a^{1/r_i}\le a^{1/\delta}$.
Taking the union over all $i$, 
we obtain a family $\set{J_{i,j}}_{i,j}$ of intervals
with diameters $\le a^{1/\gd}$
covering $\phi_\rho(E\setminus\cD_\rho)$.
Summing the $\tu$-costs of these intervals, we obtain by \eqref{ste6}
\begin{align}\label{ste7}
  \Hb_{\tu}^{a^{1/\gd}}(\phi_\rho(E\setminus \cD_\rho))
\le \sum_i \sum_j \tu(|J_{i,j}|)
\ll_{a,\rho,u}\sum_i u(r_i).
\end{align}
Taking the infimum over the original cover $\set{I_i}$, 
and letting $\delta\downarrow0$ 
(which implies $a^{1/\gd}\to0$)
yields 
\begin{align}\label{ste8}
  \Hb_{\widetilde u}\bigl(\phi_\rho(E)\bigr)
=   \Hb_{\widetilde u}\bigl(\phi_\rho(E\setminus\cD_\rho)\bigr)
\ll_{a,\rho,u}\Hb_u(E).
\end{align}
Together with \eqref{eq:ph-transfer-lower}, this proves 
\eqref{pt2}.

For $u(t)=t^s$, the image gauge $\tu=h_1^s=h_s$, and thus \eqref{pt2} yields
\eqref{pt3}. 
Then \eqref{pt5} 
follows from \eqref{pt3} and the definitions \eqref{dimH}
and \eqref{dimlog}, and \eqref{pt4} follows from \eqref{dimlog00}.
\end{proof}

\subsection{Diophantine estimates for the coding map}

To prove \refT{thm:ph-dimension} we adapt the proof of
\refT{thm:ph-transfer}, using the following gap estimates in place
of those in \refL{lem:rn2}.
\begin{lemma}\label{lem:dio-orbit}
Suppose that $\rho\in\Irr$, $w\ge1$, and $c>0$ satisfy
\begin{equation}\label{eq:rotation-dio}
  \|m\rho\|\ge c m^{-w}\qquad(m\ge1).
\end{equation}
Then there is a constant $D_{\rho,w,c}>0$ such that, for all $n\ge1$,
\begin{equation}\label{eq:dio-orbit-gaps}
c n^{-w} \le \chr_n \le
  r_n\le D_{\rho,w,c}\,n^{-1/w}.
\end{equation}
\end{lemma}

\begin{proof}
First, the difference between any two adjacent points in $P_n$ is 
of the type $\pm(m\rho-\ell)$ for some integers $1\le m\le n$ and $\ell$,
and thus the length of the gap is at least 
$\norm{m\rho}\ge c m^{-w}\ge c n^{-w}$ 
by the assumption \eqref{eq:rotation-dio}.
Hence, $\chr_n\ge c n^{-w}$, showing the lower bound in
\eqref{eq:dio-orbit-gaps}.

For the upper bound, let $q_k\le n<q_{k+1}$ with $k\ge2$.
Then
\eqref{eq:rotation-dio} and \eqref{cf3} give
\begin{align}
  c q_k^{-w}\le\|q_k\rho\|<q_{k+1}^{-1},
\end{align}
and thus
\begin{align}
  q_k^{-1} < c^{-1/w}q_{k+1}^{-1/w}
< c^{-1/w}n^{-1/w}
.\end{align}
Hence, Lemma~\ref{lem:three-gap} and monotonicity of $r_n$
imply
\begin{align}
  r_n\le r_{q_k}\le\frac2{q_k}\le2c^{-1/w}n^{-1/w}.
\end{align}
This proves the upper bound in \eqref{eq:dio-orbit-gaps}
for all $n\ge q_2$. 
Enlarge the constant to cover the finitely many $n<q_2$.
\end{proof}

\begin{proof}[Proof of Theorem~\ref{thm:ph-dimension}]
Fix $\varepsilon>0$ and put $w=1+\varepsilon$.  Since
$\mu_{\mathrm{irr}}(\rho)=2$, there is a constant $c>0$ such that
\begin{align}
  |\rho-p/q|\ge c q^{-2-\varepsilon}
\end{align}
for every reduced rational $p/q$.  Indeed, 
by \eqref{irr}, 
only finitely many fractions
violate this inequality with $c=1$, and some smaller positive $c$ covers
those exceptions too.  The same bound holds for an unreduced fraction
$\ell/m$ with denominator $m$, since its reduced denominator is at most
$m$.  Thus
$\|m\rho\|\ge c m^{-1-\eps}=c m^{-w}$ for every $m\ge1$, as required in
Lemma~\ref{lem:dio-orbit}. Hence \eqref{eq:dio-orbit-gaps} holds for some
constant $D_{\rho,w,c}$.

To estimate the inverse coding map, we argue as in the proof of
Lemma~\ref{lem:ph-inverse}.  For $x,y\in\oi$ with $x<y$, put $d=y-x$
and take
\begin{align}
  n:=\left\lceil(2D_{\rho,w,c}/d)^w\right\rceil
.\end{align}
Then \eqref{eq:dio-orbit-gaps} implies
$r_n\le d/2$, so $(x,y)$ contains a  point $x_i=\frax{i\rho}$ with $i\le n$.  
The jump of $\phi_\rho$ at $x_i$ gives, as in \eqref{bt4},
for $\Delta:=\phi_\rho(y)-\phi_\rho(x)$,
\begin{align}
  \Delta\ge(1-a)a^{i-1}\ge(1-a)a^{n-1},
\end{align}
and thus
\begin{align}    
  L(\Delta)
\ll_a n
\ll_{a,\rho,\varepsilon}d^{-w}.
\end{align}
Hence, recalling \eqref{LL},
\begin{align}
  y-x = d \ll_{a,\rho,\varepsilon} L(\gD)^{-1/w} 
=h_{1/w}(\gD).
\end{align}
As in the proof of Lemma~\ref{lem:ph-inverse}, it follows that
\begin{equation}\label{eq:ph-dio-inverse}
  \diam\bigl(\phi_\rho^{-1}(J)\bigr)
  \ll_{a,\rho,\varepsilon}h_{1/w}(|J|)
\end{equation}
for intervals $J$ with $0<|J|\le1$; this holds trivially also for degenerate
intervals $J$ with $|J|=0$ since $\phi_\rho$ is injective.

We now argue as in the proof of \refT{thm:ph-transfer},
with $h_1$ replaced by $h_{1/w}$ and taking $u(t)=t^s$ and thus
$\tu=u\circ h_{1/w}=h_{s/w}$.
Pulling back interval covers of
$\phi_\rho(E)$  and using \eqref{eq:ph-dio-inverse}
then gives, 
in analogy to \eqref{eq:ph-transfer-lower},
for every $s>0$,
\begin{equation}\label{eq:ph-dio-lower}
  \Hb^s(E)\ll_{a,\rho,\varepsilon,s}
  \Hb_{h_{s/w}}\bigl(\phi_\rho(E)\bigr).
\end{equation}

For the reverse estimate, remove the countable set $\mathcal D_\rho$
used in the proof of Theorem~\ref{thm:ph-transfer}.  Given an interval
$I\subseteq[0,1]$ of length $r\in(0,1)$, take
$n=\lceil r^{-1/w}\rceil$.
The lower bound in \eqref{eq:dio-orbit-gaps} 
shows that $I$
contains at most
\begin{align}\label{fr1}
  1+rc^{-1}n^w\le1+2^w/c
\end{align}
points of $P_n$.  Hence $I$ meets a bounded number of gaps, whose
corresponding components of $F_n$ cover
$\phi_\rho(I\setminus\mathcal D_\rho)$.  Each component has diameter at
most $a^n$, and their total $h_{ws}$-cost is bounded by
\begin{align}\label{fr2}
  C_{\rho,\varepsilon}h_{ws}(a^n)
  \ll_{a,\rho,\varepsilon,s}n^{-ws}
  \le C_{a,\rho,\varepsilon,s}r^s.
\end{align}
Applying this construction to interval covers of $E$ 
as in the last part of the proof of 
Theorem~\ref{thm:ph-transfer} 
gives
\begin{equation}\label{eq:ph-dio-upper}
  \Hb_{h_{ws}}\bigl(\phi_\rho(E)\bigr)
=
  \Hb_{h_{ws}}\bigl(\phi_\rho(E\setminus\cD_\rho)\bigr)
  \ll_{a,\rho,\varepsilon,s}\Hb^s(E),
\end{equation}
since a cover of $E$ of mesh $\delta$ gives a cover of 
$\phi_\rho(E\setminus\cD_\rho)$
of mesh at most $a^{\delta^{-1/w}}\to0$ as $\gd\downto 0$.

Write $d=\dimH E$.  For $0<s<d$, \eqref{eq:ph-dio-lower} and \eqref{dimH00}
give $\Hb_{h_{s/w}}(\phi_\rho(E))=\infty$, and thus
$\dimlog(\phi_\rho(E))\ge s/w$;
for $s>d$,
\eqref{eq:ph-dio-upper} and \eqref{dimH00}
give $\Hb_{h_{ws}}(\phi_\rho(E))=0$, and thus
$\dimlog(\phi_\rho(E))\le ws$.
Consequently,
\begin{align}\label{fr3}
  d/w\le\dimlog\phi_\rho(E)\le wd,
\end{align}
where the lower bound is automatic if $d=0$.  Letting
$\varepsilon\downarrow0$ and thus $w\to1$ proves the equality
\eqref{eq:ph-dimension}.  

Since $\Lpm$ differs
from $\phi_\rho([0,1])$ by a countable set, taking $E=[0,1]$ also gives
$\dimlog\Lpm=\nobreak1$.
\end{proof}

\begin{proof}[Proof of Theorem~\ref{thm:ph-exps}]
Put, using \eqref{eq:irr-denominators},
\begin{align}\label{ste20}
  \sigma:=\limsup_{k\to\infty}
  \frac{\log q_{k+1}}{\log q_k}
  =\mu_{\mathrm{irr}}(\rho)-1.
\end{align}
Suppose first that $\sigma<\infty$ and let $0<\beta<1/\sigma$.
Choose $v>\sigma$ with $v\beta<1$.  
Then, for all sufficiently large $k$,
$q_{k+1}\le q_k^v$.  If $a^{q_{k+1}}<t\le a^{q_k}$, then
$L(t)\ll_a q_{k+1}$ and thus, 
with $h_{a,\rho}$ as in \eqref{tph1},
\begin{align}\label{ste21}
  \frac{h_\beta(t)}{h_{a,\rho}(t)}
  =\frac{q_k}{L(t)^\beta}
  \gg_{a,\beta}\frac{q_k}{q_{k+1}^\beta}
  \ge q_k^{1-v\beta}\longrightarrow\infty,
\end{align}
as $t\downarrow0$ and thus $k\to\infty$.
Hence, Theorem~\ref{thm:phase} and Lemma~\ref{lem:gauge-comparison}
give $\Hb_{h_\beta}(\Lpm)=\infty$.  
Thus, $\dimlog(\Lpm)\ge\gb$, which yields the lower bound $1/\gs$
in~\eqref{eq:ph-exp-bounds}.

For the upper bound, take $\beta>1/\sqrt\sigma$.
(Recall that this means any $\beta>0$ when $\sigma=\infty$.)  
Choose
$u$ with $\beta^{-2}<u<\sigma$.  There are infinitely many $k$ for
which, writing $q=q_k$ and $Q=q_{k+1}$, we have $Q\ge q^u$;
consider only such $k$.
Then, \eqref{ce0} in  Lemma~\ref{lem:ph-two-scale} gives
\begin{align}\label{ste22}
  \Hb_{h_\beta}^{a^q}(\Lpm)
  &\ll_{a,\beta}\left(\frac{q}{Q^{\beta^2}}\right)^{1/(1+\beta)}
  \le q^{(1-u\beta^2)/(1+\beta)}\longrightarrow0,
\end{align}
as $q\to\infty$ along this subsequence.  Since $a^q\to0$, we obtain
$\Hb_{h_\beta}(\Lpm)=0$ and hence $\dimlog(\Lpm)\le\gb$.
Since this holds
for every $\beta>1/\sqrt\sigma=1/\sqrt{\tau-1}$, we have
the upper bound in~\eqref{eq:ph-exp-bounds};
when $\sigma=\infty$, 
this gives the Liouville number assertion~\eqref{eq:ph-liouville}.
\end{proof}

\section{The exceptional parameter set}\label{sec:parameter}

Throughout this section $a\in(0,1)$ is fixed, $\lambda_a:=\log(1/a)$,
and $g_a$ is the increasing map defined in \eqref{eq:ga-def}, which maps a 
rotation number $\rho$ to the corresponding parameter $b=g_a(\rho)$.

\subsection{A global Farey transfer principle}\label{subsec:fa-transfer}
The least separating denominator 
$Q(x,y)$
defined in \eqref{eq:fa-distance}
controls parameter distances uniformly
on $\Irr$, as shown in the following lemma.
The bounds in \eqref{eq:fa-height} below are related to estimates
in Laurent and Nogueira~\cite{LN18}; in particular, the lower bound follows
easily from \cite[Theorem~4(ii)]{LN18}.

\begin{lemma}\label{lem:fa-height}
For distinct $x<y$ in $\Irr$, put $N=Q(x,y)$.  Then
\begin{equation}\label{eq:fa-height}
 (1-a)^2a^{N-1}\le g_a(y)-g_a(x)
                   \le (3-2a)a^{N-1}.
\end{equation}
Consequently, uniformly over all such pairs,
\begin{equation}\label{eq:fa-log-height}
L\bigpar{g_a(y)-g_a(x)}=
 \log\frac{e}{g_a(y)-g_a(x)}=\lambda_a Q(x,y)+O_a(1).
\end{equation}
\end{lemma}

\begin{proof}
By the definition \eqref{eq:ga-def}, we have
\begin{align}\label{tun1}
g_a(y)- g_a(x)=  (1-a)^2\sum_{m\ge1}a^{m-1}\bigpar{\ceil{my}-\ceil{mx}}.
\end{align}
It follows from the definition \eqref{eq:fa-distance} that 
the difference $\ceil{my}-\ceil{mx}$ is 0 for $m<N$,
at least 1 for $m=N$, and nonnegative for all $m$.
Thus, the lower bound in \eqref{eq:fa-height} follows immediately 
from \eqref{tun1} 
by keeping only the first positive term, $m=N$.
(Cf.\ \cite[(74)]{JO} where we used the same argument with
$m=\floor{1/(y-x)}+1$, which need not be the first positive term.)

For the upper bound,
put $d=y-x$. As just noted, $\ceil{(N-1)x}=\ceil{(N-1)y}$, which, 
since $N\ge2$, gives $d<1/(N-1)$.  
Furthermore, for any $m\ge1$, 
$\ceil{my}-\ceil{mx}<1+my-mx=1+md$.
Hence, \eqref{tun1} implies
\begin{align}\label{tunh}
 g_a(y)-g_a(x)
 &\le (1-a)^2\sum_{m\ge N}a^{m-1}(md+1)\notag\\
 &=a^{N-1}\bigl((1-a)+((1-a)N+a)d\bigr)\notag\\
 &\le a^{N-1}\left(2(1-a)+\frac1{N-1}\right)
 \le (3-2a)a^{N-1}.
\end{align}
This proves \eqref{eq:fa-height}.
Taking logarithms proves~\eqref{eq:fa-log-height}.
\end{proof}

Recall the definition of Farey sequence and Farey parents in 
\refS{subsec:Farey}.

\begin{lemma}\label{lem:fa-parents}
Let $x<y$ belong to $\Irr$.  There is a unique reduced fraction $u/v$
in $(x,y)$ with $v:=Q(x,y)$.  Its Farey parents $p_-/q_-<p_+/q_+$ satisfy
\begin{equation}\label{eq:fa-parent-bracket}
  \frac{p_-}{q_-}<x<\frac uv<y<\frac{p_+}{q_+},
  \qquad v=q_-+q_+,\qquad p_+q_--p_-q_+=1.
\end{equation}
\end{lemma}

\begin{proof}
By \eqref{eq:fa-distance},
no rational number with denominator less than $v$ lies in $(x,y)$.  If two
fractions of denominator $v$ lay there, then two consecutive such fractions
would be neighbours in the Farey sequence of order $v$, 
which is impossible, see \cite[Theorem 31]{HardyW}.
Thus $u/v$ is unique.
Its Farey parents have denominators less than $v$ and satisfy the two
identities in \eqref{eq:fa-parent-bracket}.  Neither parent can lie
in $(x,y)$ since their denominators are less than $v$, 
and neither can equal $x$ or $y$ since these are irrational.  This proves
the stated ordering.
\end{proof}

\begin{proof}[Proof of Theorem~\ref{thm:fa-transfer}]
Let $V\subseteq\Irr$ have at least two points.  
Its diameter in the Farey metric in \eqref{eq:fa-distance} 
has the form $\diam_{\mathrm F}V=1/N$, since the supremum of a
nonempty subset of $\{1/2,1/3,\ldots\}$ is attained.  Applying
\eqref{eq:fa-height} to all pairs in $V$, and to one pair with $Q=N$, gives
\begin{align}
 (1-a)^2a^{N-1}\le\diam g_a(V)\le(3-2a)a^{N-1}.
\end{align}
It follows that
\begin{equation}\label{eq:fa-uni-cost}
 \frac{h_\beta(\diam g_a(V))}
      {(\diam_{\mathrm F}V)^\beta}
       \longrightarrow\lambda_a^{-\beta}
 \quad\text{as }\diam_{\mathrm F}V\longrightarrow0,
\end{equation}
uniformly over all sets $V$,
and, in particular,
\begin{equation}
  \label{tun3}
h_1(\diam g_a(V))\asymp_a\diam_{\mathrm F}V.
\end{equation}

Fix $0<\varepsilon<\lambda_a^{-\beta}$.  For all sufficiently small
$\diam_{\mathrm F}V$, 
\eqref{eq:fa-uni-cost} implies
\begin{equation}\label{tun2}
(\lambda_a^{-\beta}-\eps) (\diam_{\mathrm F}V)^\beta
\le  h_\beta(\diam g_a(V))
\le (\lambda_a^{-\beta}+\eps) (\diam_{\mathrm F}V)^\beta
.\end{equation}
This trivially holds for singletons $V$ too.
In the definition of Hausdorff measure (see \refS{SSHausdorff}), we
may intersect each member of a cover with the set being covered.
Since $g_a$ is injective, covers of $E\subseteq\Irr$ by subsets of $E$
then correspond bijectively to covers of $g_a(E)$ by subsets of $g_a(E)$.
By \eqref{tun3}, the meshes of corresponding covers tend to zero
together.
Hence, \eqref{tun2} implies,
taking infima over covers and letting their meshes tend to zero,
\begin{align}
 (\lambda_a^{-\beta}-\varepsilon)\Hb^\beta_{\mathrm F}(E)
 \le \Hb_{h_\beta}(g_a(E))
 \le (\lambda_a^{-\beta}+\varepsilon)\Hb^\beta_{\mathrm F}(E).
\end{align}
Letting $\varepsilon\downarrow0$ proves
\eqref{eq:fa-transfer}, which immediately implies \eqref{eq:fa-tr2}.

Similarly, if $u$ is a doubling gauge, then \eqref{tun3} implies
$u\circ h_1(\diam g_a(V))\asymp_{a,u}u(\diam_{\mathrm F}V)$,
and \eqref{eq:fa-tr3} follows.
\end{proof}

\begin{remark}\label{rem:fa-transfer}
Theorem~\ref{thm:fa-transfer} implies
$\dimlog g_a(E)=\dimF E$ for every $E\subseteq\Irr$.
For $\beta>0$, it also gives
\begin{align}
  \lambda_{a_1}^{\beta}\Hb_{h_\beta}(g_{a_1}(E))
  =\lambda_{a_2}^{\beta}\Hb_{h_\beta}(g_{a_2}(E)),
  \qquad a_1,a_2\in(0,1).
\end{align}
\end{remark}

\subsection{Finite-alphabet Diophantine classes}\label{SS:finite-alpha}
Let $A\subset\N$ 
be a finite set with $2\le|A|<\infty$; then  the set $\CF_A$ in \eqref{CF}
is a Cantor set.
Write
$s_A:=\dimH\CF_A$ and $M_A:=\max A$.

For $d\in \bbN$, put $\psi_d(x):=(d+x)^{-1}$, and for a word
$\go=a_1\cdots a_n$ with $a_i\in\bbN$, let 
$\psi_\omega:=\psi_{a_1}\circ\cdots\circ\psi_{a_n}$; for the empty word,
$\psi_\emptyset$ is the identity.  
Then $\psi_\go$ is a bijection from $\oi$ onto the cylinder $\cyl(\go)$
defined in \eqref{cyl1}, 
and
the recurrences \eqref{pq} give, by induction on $n\ge0$,
\begin{equation}\label{eq:cf-mobius}
  \psi_\omega(x)=\frac{p_\omega+xp_{\omega^-}}
  {q_\omega+xq_{\omega^-}}.
\end{equation}
Hence, using $p_\go q_\goy-q_\go p_\goy=\pm1$,
\begin{equation}
  \label{cyl3}
  |\psi_\omega'(x)|=\frac{1}{(q_\omega+xq_{\omega^-})^2}.
\end{equation}
In particular, for $0\le x\le1$,
\begin{equation}\label{eq:cf-disto}
  \frac{1}{4q_\omega^2}\le|\psi_\omega'(x)|
  \le\frac{1}{q_\omega^2}.
\end{equation}

\begin{lemma}\label{lem:stopped-cyls}
Let $A\subset\N$ with $2\le|A|<\infty$.
Then there are constants $\kappa_A>0$ and $N_A\in\N$ with the following
property.  For $0<r<1$, let
\begin{align}\label{cyl4}
  \mathcal S_A(r):=\bigl\{\cyl(\omega):
  |\cyl(\omega)|\le r<|\cyl(\omega^-)|\bigr\},
\end{align}
where $\omega$ ranges over nonempty finite words over $A$.  
This family is finite and
covers $\CF_A$.  Its members have disjoint interiors and lengths in
$[\kappa_A r,r]$, and every interval of length $r$ meets at most $N_A$
members of this family.
\end{lemma}

\begin{proof}
The convergent denominators of any continued fraction grow at least as fast
as the Fibonacci numbers; more precisely, $q_k\ge F_{k+1}$
(cf.~\refE{ex:golden-mean}). Hence, 
\eqref{eq:cyl-length} shows that
if a word $\go$ has length $|\go|=n\ge1$, then
\begin{align}\label{fib}
  |\cyl(\go)|\le q_n^{-2}\le F_{n+1}^{-2}.
\end{align}
Consequently, if $\cyl(\go)\in \cS_A(r)$, then
$r<|\cyl(\goy)|\le 1/F_{|\go|}^2$, and thus
$|\go|\le C_r$. Hence, $\cS_A(r)$ is a finite set.

If $x\in\CF_A$, stop its continued fraction expansion at the first prefix
$\go$ with cylinder length $|\cyl(\go)|\le r$.
Such a prefix exists by the argument just given, and $x\in\cyl(\go)$;
thus the family $\cS_A(r)$ covers $\CF_A$.

If $\cyl(\go_1)$ and $\cyl(\go_2)$ are two distinct elements in $\cS_A(r)$,
then neither of $\go_1$ and $\go_2$ can be a prefix of the other. 
If the interiors of the cylinders overlapped, 
then the intersection would contain an
irrational number $x$ whose continued fraction expansion would begin with
both words, which is impossible.  
Hence the intervals $\cyl(\go)$ in $\cS_A$ have disjoint interiors.

If $\go$ is a word over $A$ with length $n\ge1$, and we write
$\nu:=\goy$ and $d:=\go_n$,
then \eqref{eq:cyl-length} and \eqref{pq} give, using $q_{\nu^-}\le q_\nu$,
\begin{align}
  \frac{|\cyl(\omega)|}{|\cyl(\nu)|}
  =\frac{q_\nu(q_\nu+q_{\nu^-})}
  {(dq_\nu+q_{\nu^-})((d+1)q_\nu+q_{\nu^-})}
  \ge\frac{1}{(M_A+1)^2}=: \kappa_A.
\end{align}
Hence, \eqref{cyl4} implies that if $\cyl(\go)\in\cS_A(r)$, then
$r\ge |\cyl(\go)| \ge \kk_A |\cyl(\goy)|>\kk_A r$.

Every  cylinder in $\cS_A$ meeting an interval $I$ of length $r$ lies in the
interval 
obtained by enlarging $I$ by $r$ at both ends.  This interval has length
$3r$, so at most $N_A:=\floor{3/\kappa_A}$ such cylinders meet $I$.
\end{proof}

Consider the functions $\psi_d$ ($d\in A$) as maps
on the interval
\begin{align}
  X_A:=\left[\frac{1}{M_A+1},1\right].
\end{align}
Each $\psi_d$ maps $X_A$ into itself.  The images 
$\psi_d(X_A)$ are separated by
positive gaps: writing $c=(M_A+1)^{-1}$, for $d<e$ in $A$ we have
\begin{align}
  \sup\psi_e(X_A)=\frac1{e+c}
  <\frac1{d+1}=\inf\psi_d(X_A).
\end{align}
Moreover,
\begin{equation}\label{eq:unif-contr-cf}
  \sup_{d\in A}\sup_{x\in X_A}|\psi_d'(x)|
  \le\left(\frac{M_A+1}{M_A+2}\right)^2=:r_A<1.
\end{equation}
Thus the maps $\psi_d$, $d\in A$, are uniformly contracting on $X_A$.
(Note that this includes $\psi_1$ when $1\in A$
because we consider $X_A$ and not the
entire interval $\oi$.)
The maps $\psi_d$ extend  to the common open interval $V:=\bigpar{1/(M_A+2),2}$
containing $X_A$, and using the properties just shown, it is immediately
verified that $\set{\psi_d:d\in A}$ is 
a finite conformal iterated function system as defined in 
\cite[Section 2]{MauldinUrbanski96},
see also \cite[Section~1]{MauldinUrbanski99} for these systems.
In particular, the bounded distortion property \cite[(2.9)]{MauldinUrbanski96}
follows since \eqref{eq:cf-disto} extends to $x\in[0,2]$ with lower
bound $1/(9q_\go^2)$.
The limit set of this iterated function system is $\CF_A$.

\begin{lemma}\label{lem:gibbs}
Let $A\subset\N$ with $2\le|A|<\infty$, and recall that $s_A=\dimH\CF_A$.
Then there is a probability measure $\lambda_A$ supported on
$\CF_A$ such that, for every finite word
$\omega$ over $A$,
\begin{align}\label{lg1}
  4^{-s_A}q_\omega^{-2s_A}\le\lambda_A(\cyl(\omega))
  \le q_\omega^{-2s_A},
\end{align}
and, with $N_A$ as in Lemma~\ref{lem:stopped-cyls}, for every interval $I\subset\R$,
\begin{align}\label{lg2}
  \lambda_A(I)\le N_A2^{s_A}|I|^{s_A}.
\end{align}
Consequently, $0<\Hb^{s_A}(\CF_A)<\infty$.
\end{lemma}

\begin{proof}
The finite-alphabet pressure
\begin{align}\label{lg3}
  P_A(t):=\lim_{n\to\infty}\frac1n
  \log\sum_{\omega\in A^n}\|\psi_\omega'\|_\infty^t,
  \qquad t\ge0,
\end{align}
where the norm is the supremum 
of $|\psi_\omega'|$
over $X_A$, exists by subadditivity, see
\cite[Section~3]{MauldinUrbanski96}.
The  derivatives $\psi_d'(x)$
are bounded away from zero on $X_A$; put
$m_A=\min_{d\in A,\,x\in X_A}|\psi_d'(x)|>0$.  
Hence, recalling \eqref{eq:unif-contr-cf}, 
\begin{align}\label{mou1}
0<  m_A \le |\psi_d'(x)|\le r_A<1.
\qquad d\in A,\; x\in X_A.
\end{align}
The chain rule gives $m_A^n\le |\psi'_\go(x)|\le r_A^n$ for every $\go\in A^n$
and $x\in X_A$.
Consequently,
for $t\ge s\ge0$,
\begin{align}\label{mou2}
  P_A(s)+(t-s)\log m_A\le P_A(t)
  \le P_A(s)+(t-s)\log r_A.
\end{align}
Furthermore, 
$P_A(0)=\log|A|\in(0,\infty)$.
Thus, recalling $r_A<1$,  
$P_A$ is finite, continuous, and strictly decreasing on $[0,\infty)$,
with $P_A(t)\to-\infty$ as $t\to\infty$.  
Hence, there exists a unique $t>0$ such that $P_A(t)=0$.
The dimension
formula and existence theorem for regular conformal systems
\cite[Theorem~3.15 and Lemma~3.13]{MauldinUrbanski96} identify 
this zero of $P_A$
with the Hausdorff dimension $s_A:=\dimH \CF_A$, 
and show the existence of an $s_A$-conformal probability measure $\lambda_A$ on
$\CF_A$ 
(see \cite[(2.11)--(2.12)]{MauldinUrbanski96} for the definition).
See also \cite[Section~1]{MauldinUrbanski99} for continued-fraction
systems.

It follows from the definition of conformal measure and the chain rule that, 
see \cite[(2.13)]{MauldinUrbanski96},
for every
Borel set $B\subseteq\CF_A$,
\begin{equation}\label{conf-word}
  \lambda_A(\psi_\omega(B))
  =\int_B|\psi_\omega'(x)|^{s_A}\,d\lambda_A(x).
\end{equation}
Taking $B=\CF_A$, using
$\psi_\omega(\CF_A)=\cyl(\omega)\cap\CF_A$, and applying
\eqref{eq:cf-disto}, we obtain
\begin{equation}\label{conf-cyl}
  4^{-s_A}q_\omega^{-2s_A}
  \le\lambda_A(\cyl(\omega))\le q_\omega^{-2s_A},
\end{equation}
proving \eqref{lg1}.

For an interval $I$ of length $r\in(0,1)$, apply
Lemma~\ref{lem:stopped-cyls}.
At most $N_A$ cylinder sets $\cyl(\go)$ in $\cS_A$  meet
$I$, each of length $|\cyl(\go)|\le r$.  
Since \eqref{eq:cyl-length} implies
$q_\omega^{-2}\le2|\cyl(\omega)|$, \eqref{conf-cyl} yields for each
such cylinder $\gl_A(\cyl(\go))\le(2r)^{s_A}$; consequently,
\begin{align}\label{lg4}
  \lambda_A(I)\le N_A2^{s_A}r^{s_A},
\qquad |I|=r.
\end{align}
The same estimate holds trivially also for $r\ge1$ and $r=0$,
showing \eqref{lg2}.
The mass distribution principle thus gives
(similarly to \eqref{nt91}),
$\Hb^{s_A}(\CF_A)>0$.

To show a finite upper bound, we use the cover of $\CF_A$ by the cylinders
$\set{\cyl(\go):\go\in A^n}$. 
Their maximal diameter tends to zero as \ntoo{} by \eqref{fib},
and, using \eqref{eq:cyl-length} and \eqref{conf-cyl},
\begin{align}
  \sum_{\omega\in A^n}|\cyl(\omega)|^{s_A}
  \le\sum_{\omega\in A^n}q_\omega^{-2s_A}
  \le4^{s_A}\sum_{\omega\in A^n}\lambda_A(\cyl(\omega))=4^{s_A}.
\end{align}
Hence, $\Hb^{s_A}(\CF_A)\le 4^{s_A}$,
completing the proof.
\end{proof}

\subsection{A logarithmic transfer principle}

\begin{lemma}\label{lem:rational-between}
Let $A\subset\N$ with $2\le|A|<\infty$,
and put $M_A:=\max A$.
For any distinct $x<y$ in $\CF_A$, there is a rational $p/q\in(x,y)$
with
\begin{align}\label{ltp1}
  q\le (M_A+1)|x-y|^{-1/2}.
\end{align}
\end{lemma}

\begin{proof}
Let $\omega$ be the longest common continued-fraction prefix of $x,y$.
By~\eqref{eq:cyl-length}, $|x-y|\le q_\omega^{-2}$, and hence
$q_\omega\le |x-y|^{-1/2}$.  If $d\ne e$ are the next digits, put
$r=\min(d,e)+1$.  
Then the child-cylinder boundary point
\begin{align}
  \theta_r
:=[0;\go,r]
=\frac{rp_\omega+p_{\omega^-}}{rq_\omega+q_{\omega^-}}
\end{align}
lies strictly between $x$ and $y$, regardless of the parity of
$|\omega|$.  (Also when $\go=\emptyset$.)
Since $r\le M_A$ and $q_{\omega^-}\le q_\omega$, the
denominator of $\theta_r$ is at most $(M_A+1)q_\omega$.  
\end{proof}

\begin{lemma}\label{lem:inverse-mod}
Let $A\subset\N$ with $2\le|A|<\infty$.
Then there is a constant
$C_{a,A}>0$ such that, for all $x<y$ in $\CF_A$,
\begin{align}\label{ltp3}
  |x-y|\le \frac{C_{a,A}}{L\bigl(g_a(y)-g_a(x)\bigr)^2}.
\end{align}
Consequently, for every interval $J\subset\R$ with $0<|J|\le1$,
\begin{align}\label{ltp4}
  \diam\bigl(g_a^{-1}(J)\cap \CF_A\bigr)
  \le \frac{C_{a,A}}{L(|J|)^2}.
\end{align}
\end{lemma}

\begin{proof}
Let $x<y$ belong to $\CF_A$.
By Lemma~\ref{lem:rational-between},
$Q(x,y)\le(M_A+1)|x-y|^{-1/2}$.  
Thus, Lemma~\ref{lem:fa-height} gives
\begin{align}\label{ltp5}
  L(g_a(y)-g_a(x))\ll_a Q(x,y)\ll_A |x-y|^{-1/2},
\end{align}
which proves the pointwise estimate \eqref{ltp3}.  
Apply it to pairs of points in
$g_a^{-1}(J)\cap\CF_A$ and take the supremum to obtain \eqref{ltp4}.
\end{proof}

\begin{lemma}\label{lem:cyl-denominator}
Let $\omega$ be a finite continued-fraction word.  
Then no rational $p/q$
with $1\le q\le q_\omega$ lies in the interior of $\cyl(\omega)$.
Consequently, if $x<y$ are irrational points of $\cyl(\omega)$, then
\begin{align}
  \lceil mx\rceil=\lceil my\rceil\qquad (1\le m\le q_\omega).
\end{align}
\end{lemma}

\begin{proof}
Suppose that $x=p/q$ lies in the interior of $\cyl(\go)$, with $p/q$ in lowest terms. Then $x$ has a
finite continued fraction expansion $[0;a_1,\dots,a_n]$ having $\go$ as a
proper prefix; let $p_k/q_k$ ($0\le k\le n$) be its convergents. 
Then, with $\ell:=|\go|<n$, we have $q=q_n>q_\ell=q_\go$,
proving the first assertion.

For the second assertion, suppose $1\le m\le q_\omega$ and
$\lceil mx\rceil<\lceil my\rceil$.  Since $x$ and $y$ are irrational,
the integer $\ell=\lceil mx\rceil$ satisfies $mx<\ell<my$.
Then $x<\ell/m<y$, contradicting the first assertion.
\end{proof}

\begin{lemma}\label{lem:image-cyl}
Let $A\subset\N$ with $2\le|A|<\infty$.
For every
finite word
$\omega$ over $A$, let
\begin{align}
  J_\omega:=\left[\inf_{\rho\in\CF_A\cap\cyl(\omega)}g_a(\rho),
  \sup_{\rho\in\CF_A\cap\cyl(\omega)}g_a(\rho)\right].
\end{align}
Then there is a constant $C_a>0$ such that
\begin{equation}\label{eq:image-cyl}
  |J_\omega|\le C_a a^{q_\omega}.
\end{equation}
Consequently, for every $s>0$,
\begin{equation}\label{eq:image-cyl-gauge}
  h_{2s}(|J_\omega|)\ll_{a,s}q_\omega^{-2s}
  \ll_s |\cyl(\omega)|^s.
\end{equation}
\end{lemma}

\begin{proof}
Lemma~\ref{lem:cyl-denominator} gives $Q(x,y)\ge q_\omega+1$
for any distinct $x,y\in\CF_A\cap\cyl(\omega)$.  Hence
Lemma~\ref{lem:fa-height} gives
\begin{align}
  |g_a(x)-g_a(y)|\le(3-2a)a^{q_\omega}.
\end{align}
Taking the supremum proves~\eqref{eq:image-cyl}, with a constant
independent of $A$.  
Taking logarithms in \eqref{eq:image-cyl} yields
$L(|J_\omega|)\gg_a q_\omega$.  
Thus
$h_{2s}(|J_\omega|)\ll_{a,s}q_\omega^{-2s}$.
Finally, \eqref{eq:cyl-length} implies
$q_\omega^{-2}\le2|\cyl(\omega)|$, and
\eqref{eq:image-cyl-gauge} follows.
\end{proof}

The two estimates yield a pointwise comparison on $\CF_A$.

\begin{proposition}\label{prop:parameter-mod}
Let $A\subset\bbN$ with $2\le|A|<\infty$.
Then there is a constant $C_{a,A}\ge1$ such that, for all distinct
$x,y\in\CF_A$,
\begin{equation}\label{eq:parameter-mod}
  C_{a,A}^{-1}|x-y|
  \le h_2\bigl(|g_a(x)-g_a(y)|\bigr)
  \le C_{a,A}|x-y|.
\end{equation}
\end{proposition}

\begin{proof}
Lemma~\ref{lem:inverse-mod} gives the first inequality.  To prove the
second, recall that the first-level intervals $\psi_d(X_A)$ ($d\in A$) 
are separated by positive gaps.  The finitely many compact sets
$\psi_d(\CF_A)$ ($d\in A$) are therefore separated by some distance $\eta_A>0$.

Let $\omega$ be the longest common prefix of $x$ and $y$.  Write
$x=\psi_\omega(u)$ and $y=\psi_\omega(v)$, where $u,v\in\CF_A$ have
different first digits.  Then $|u-v|\ge\eta_A$, and the mean value
theorem together with \eqref{eq:cf-disto} gives
\begin{equation}\label{eq:common-prefix-distance}
  \frac{\eta_A}{4q_\omega^2}\le|x-y|\le q_\omega^{-2}.
\end{equation}
Hence,
Lemma~\ref{lem:image-cyl}, with $s=1$,
gives
\begin{align}\label{mum1}
  h_2\bigl(|g_a(x)-g_a(y)|\bigr)
  \ll_{a,A}q_\omega^{-2}\ll_A|x-y|,
\end{align}
completing the proof.
\end{proof}

\begin{proof}[Proof of Theorem~\ref{thm:parameter-transfer}]
Fix a doubling gauge $u$ and write $\widetilde u=u\circ h_2$ near zero.
Let $C=C_{a,A}$ be the constant in Proposition~\ref{prop:parameter-mod}.

For the lower bound, let $\{U_j\}$ cover $g_a(E)$, with
$t_j:=\diam U_j\le\delta$, and let $J_j$ be the interval hull of $U_j$.  
Then the
sets $V_j:=g_a^{-1}(J_j)\cap\CF_A$ cover $E$, and
\eqref{eq:parameter-mod} gives
\begin{align}\label{mum2}
  \diam V_j\le C h_2(t_j).
\end{align}
By the doubling property,
\begin{align}\label{mum3}
  \Hb_u^{C h_2(\delta)}(E)
  \ll_{a,A,u}\sum_j u(h_2(t_j))
  =\sum_j\widetilde u(t_j).
\end{align}
Taking the infimum over the covers and letting $\delta\downarrow0$ gives
\begin{equation}\label{eq:measure-transfer-lower}
  \Hb_u(E)\ll_{a,A,u}\Hb_{\widetilde u}(g_a(E)).
\end{equation}

For the reverse bound, cover $E$ by sets $V_j$ of diameters
$r_j\le\delta$, and let $W_j$ be the interval hull of
$g_a(V_j\cap\CF_A)$, omitting empty sets.  Taking suprema in the second
inequality in \eqref{eq:parameter-mod}, using the continuity of $h_2$, gives
\begin{align}\label{mum4}
  h_2(\diam W_j)\le C r_j,
\end{align}
and consequently
\begin{align}\label{mum5}
  \widetilde u(\diam W_j)\ll_{a,A,u}u(r_j).
\end{align}
It follows from \eqref{mum4} and \eqref{LL} that
if $C\delta<1$, then every $W_j$ has diameter 
at most
$\exp(1-(C\delta)^{-1/2})$, which tends to zero as $\delta\downarrow0$.
Hence, summing \eqref{mum5} over all $W_j$, taking the infimum over covers
$\set{V_j}$, and then letting $\delta\downarrow0$ yields
\begin{equation}\label{eq:measure-transfer-upper}
  \Hb_{\widetilde u}(g_a(E))\ll_{a,A,u}\Hb_u(E).
\end{equation}

In the special case $u(t)=t^s$, the image gauge $\tu$
is $h_{2s}$.  
Thus \eqref{nova2} then is the same as \eqref{nova3}.
Finally, \eqref{nova4} follows from \eqref{nova3}.
\end{proof}

\begin{proof}[Proof of Corollary~\ref{cor:exact}]
Apply \eqref{nova4} and \eqref{nova3} in 
Theorem~\ref{thm:parameter-transfer} to $E:=\CF_A$, and use
$0<\Hb^{s_A}(\CF_A)<\infty$ from Lemma~\ref{lem:gibbs}.
\end{proof}

\subsection{Critical gauges and the full exceptional set}

Bonahon and Zhu~\cite[Appendix, Proposition~36 and Lemmas~38--39]{BonahonZhu04}
proved that
\begin{align}
  \dimF\Irr=2
\qquad\text{and}\qquad 
\Hb^2_{\mathrm F}(\Irr)=0.
\end{align}
Theorem~\ref{thm:fa-transfer} therefore gives
Theorem~\ref{thm:exceptional}.  For a direct proof, we group the 
numbers with a large next continued-fraction digit into a single covering
interval. 

\begin{lemma}\label{lem:large-digit-block}
Let $\omega$
be a finite continued-fraction word, possibly empty, and let
$K\ge2$ be an integer.  Denote by $B_{\omega,K}$ the set of irrationals whose
continued-fraction expansion begins with $\omega$ and whose next digit is at
least $K$.  Put
\begin{align}\label{adv1}
  Q_{\omega,K}:=Kq_\omega+q_{\omega^-},
  \qquad R_{\omega,K}:=q_\omega+Q_{\omega,K}.
\end{align}
If $J_{\omega,K}$ is the interval hull of $g_a(B_{\omega,K})$, then
\begin{align}\label{adv2}
  |J_{\omega,K}|
=\diam\bigpar{g_a(B_{\omega,K})}
\le C_a a^{R_{\omega,K}}
\end{align}
and
\begin{equation}\label{eq:large-digit-block}
  h_2(|J_{\omega,K}|)\le
  \frac{C_a'}{R_{\omega,K}^2}
  \le \frac{C_a'}{K^2q_\omega^2}.
\end{equation}
The constants are independent of $\omega$ and $K$.
\end{lemma}

\begin{proof}
It follows from \eqref{pq} that
the interval hull of $B_{\omega,K}$ has endpoints,
in one order or the other,
\begin{align}\label{adv3}
  \frac{p_\omega}{q_\omega}
  \quad\hbox{and}\quad
  \frac{Kp_\omega+p_{\omega^-}}{Kq_\omega+q_{\omega^-}}.
\end{align}
These are neighbouring Farey fractions with denominators $q_\omega$ and
$Q_{\omega,K}$.  Every rational in the open interval between them therefore has
denominator at least $q_\omega+Q_{\omega,K}=R_{\omega,K}$.
(This is a well-known consequence of \eqref{tuna} and induction.)
Thus $Q(x,y)\ge R_{\omega,K}$ for
distinct $x,y\in B_{\omega,K}$, and Lemma~\ref{lem:fa-height} gives
\begin{align}\label{adv4}
  |g_a(x)-g_a(y)|\le(3-2a)a^{R_{\omega,K}-1}.
\end{align}
Taking the supremum proves the diameter estimate \eqref{adv2}.  
Taking logarithms gives
$L(|J_{\omega,K}|)\gg_a R_{\omega,K}$, and thus
$h_2(|J_{\omega,K}|)\ll_a R_{\omega,K}^{-2}$.
(Cf.~the proof of Lemma~\ref{lem:image-cyl}.)
This proves \eqref{eq:large-digit-block}, since
$R_{\omega,K}\ge Q_{\omega,K}\ge Kq_\omega$.
\end{proof}

\begin{proof}[Proof of Theorem~\ref{thm:exceptional}]
We use the maps $\psi_d(x):=(d+x)^{-1}$, $d\in A$, from
\refS{SS:finite-alpha}, now acting on $\oi$, and allow $A$ to be
infinite.  If $1\in A$, then $|\psi_1'(0)|=1$ and thus $\psi_1$ fails the
contraction condition in \cite[Section~2]{MauldinUrbanski96};
however, as pointed out in \cite[Section~1]{MauldinUrbanski99}, 
we may pass to the level-2 maps $\psi_{de}:=\psi_d\circ\psi_e$,
which form a conformal iterated function system with the same limit set $\CF_A$.

Since every irrational number in $\oi$ has an infinite continued fraction
expansion, we have $\CF_{\bbN}=\Irr$, and thus
\cite[Theorem~3.15]{MauldinUrbanski96} shows that
\begin{align}\label{adv5}
  1=\dimH(\CF_{\bbN})=\sup\set{\dimH(\CF_A):|A|<\infty},
\end{align}
where it clearly suffices to consider $A$ with $2\le|A|<\infty$.
On the other hand, for each such $A$, 
\eqref{Eag} and
Corollary~\ref{cor:exact} yield
\begin{align}\label{adv6}
  \dimlog(\Ea)=\dimlog\bigpar{g_a(\Irr)}
\ge \dimlog\bigpar{g_a(\CF_A)}
=2\dimH(\CF_A).
\end{align}
Taking the supremum over all such sets $A$ yields, by \eqref{adv5},
\begin{align}\label{adv7}
  \dimlog(\Ea)\ge 2.
\end{align}

In the opposite direction, it suffices to show that $\Hb_{h_2}(\Ea)=0$.
Fix an integer $K\ge3$ and set
$A_K:=\{1,\dots,K-1\}$.  For $n\ge0$, let
\begin{align}
  U_{K,n}:=\bigcup_{\omega\in A_K^n}\cyl(\omega),
\end{align}
where $U_{K,0}=[0,1]$.  In a cylinder $\cyl(\omega)$, the interval consisting
of points whose next digit is at least $K$ has 
endpoints \eqref{adv3} and thus
length
\begin{align}
  \frac{1}{q_\omega(Kq_\omega+q_{\omega^-})}.
\end{align}
Its relative length in $\cyl(\omega)$ is thus, 
by dividing by \eqref{eq:cyl-length}, 
\begin{align}
  \frac{q_\omega+q_{\omega^-}}{Kq_\omega+q_{\omega^-}}\ge\frac1K.
\end{align}
The interiors of the cylinders are disjoint.  
Therefore, removing these large-digit subintervals at each stage  gives
by induction
\begin{equation}\label{eq:survival-large-digits}
  |U_{K,n}|\le\left(1-\frac1K\right)^n.
\end{equation}
Since $q_\omega^{-2}\le2|\cyl(\omega)|$ by \eqref{eq:cyl-length}, it follows that
\begin{equation}\label{eq:survival-sum}
  \sum_{n\ge0}\sum_{\omega\in A_K^n}q_\omega^{-2}
  \le2\sum_{n\ge0}\left(1-\frac1K\right)^n=2K.
\end{equation}

For $x\in\Irr\setminus\CF_{A_K}$, let $[0;a_1,\dots]$ be its
continued fraction expansion and let
$n+1$ be the first index such that the digit $a_{n+1}\ge K$.
Then the preceding word $\omega:=a_1\cdots a_n$ belongs to
$A_K^n$, and $x\in B_{\omega,K}$.  Therefore,
\begin{align}\label{and1}
  \Ea
=g_a(\Irr)
\subseteq g_a(\CF_{A_K})\cup
  \bigcup_{n\ge0}\ \bigcup_{\omega\in A_K^n}J_{\omega,K}.
\end{align}
Now \eqref{eq:survival-large-digits} shows that
$\CF_{A_K}=\bigcap_{n=0}^\infty U_{K,n}$  has Lebesgue
measure zero.  Applying Theorem~\ref{thm:parameter-transfer} with $s=1$
therefore gives $\Hb_{h_2}(g_a(\CF_{A_K}))=0$.  On the other hand,
Lemma~\ref{lem:large-digit-block} and \eqref{eq:survival-sum} give
\begin{align}\label{and2}
  \sum_{n\ge0}\sum_{\omega\in A_K^n}h_2(|J_{\omega,K}|)
  \le \frac{C_a'}{K^2}
       \sum_{n\ge0}\sum_{\omega\in A_K^n}q_\omega^{-2}
  \le \frac{2C_a'}{K}.
\end{align}

Put $\delta_K:=C_a a^{K}$, an upper bound for the diameters of all
$J_{\omega,K}$ by \eqref{adv2}
and $R_{\omega,K}\ge K q_\omega\ge K$.  
Since $\Hb^{\gd_K}_{h_2}(g_a(\CF_{A_K}))\le \Hb_{h_2}(g_a(\CF_{A_K}))=0$, 
it follows from \eqref{and1} and \eqref{and2} that
\begin{align}\label{and3}
\Hb^{\gd_K}_{h_2}(\Ea)
&\le \Hb^{\gd_K}_{h_2}(g_a(\CF_{A_K}))
+
\Hb^{\gd_K}_{h_2}\biggpar{  \bigcup_{n\ge0}\ \bigcup_{\omega\in A_K^n}J_{\omega,K}}
\le   \sum_{n\ge0}\sum_{\omega\in A_K^n}h_2(|J_{\omega,K}|)
\notag\\&
  \le \frac{2C_a'}{K}. 
\end{align}
Letting $K\to\infty$ gives $\delta_K\to0$ and $2C_a'/K\to0$,
and thus
$\Hb_{h_2}(\Ea)=0$.
\end{proof}

\subsection{Irrationality exponents}\label{subsec:irrationality}
We first show that
a uniform lower bound for Diophantine approximations
controls the distortion between the
Farey and Euclidean metrics.  For $v>2$ and $c>0$, put
\begin{align}\label{dio1}
  D(v,c):=\left\{x\in\Irr:\
  \left|x-\frac pq\right|\ge c q^{-v}
  \text{ for every reduced rational }p/q\right\}.
\end{align}

\begin{lemma}\label{lem:dio-disto}
If\/ $x,y\in D(v,c)$, then
\begin{equation}\label{eq:dio-disto}
 c\,\dF(x,y)^v\le |x-y|
       \le C_{v,c}\,\dF(x,y)^{v/(v-1)}.
\end{equation}
Consequently, for every $E\subseteq D(v,c)$,
\begin{equation}\label{eq:fa-dim-bounds}
 \frac{v}{v-1}\dimH E\le\dimF E\le v\dimH E.
\end{equation}
\end{lemma}

\begin{proof}
The case $x=y$ is immediate.  Assume $x<y$ and put $N:=Q(x,y)=\dF(x,y)\qw$.
The definition \eqref{eq:fa-distance} yields a reduced fraction $p/N$
with $x<p/N<y$, which by \eqref{dio1}
gives $y-x\ge |x-p/N|\ge cN^{-v}=c\dF(x,y)^v$,
proving the first inequality in \eqref{eq:dio-disto}.

For the second inequality we argue as in Bonahon and
Zhu~\cite[proof of Lemma~38]{BonahonZhu04}.
Let $p_-/q_-<p_+/q_+$ be the Farey parents of $p/N$ from
\refL{lem:fa-parents},
and put
$m:=\min(q_-,q_+)$ and $M:=\max(q_-,q_+)$.  
The interval $(p_-/q_-,p_+/q_+)$ has length,
using \eqref{eq:fa-parent-bracket}, $1/(q_-q_+)=1/(mM)$, and contains $x$
and $y$.
The assumption $x\in D(v,c)$ prevents the two denominators
from being too unequal: the distance from $x$ to the endpoint of
denominator $m$ is at least $cm^{-v}$ and less than $1/(mM)$.
Therefore
\begin{align}
cm^{-v}\le \frac{1}{mM}
\end{align}
and thus $ M\le c^{-1}m^{v-1}$, which implies, using $m+M=q_-+q_+=N$ 
by \eqref{eq:fa-parent-bracket},   
\begin{align}
 mM\ge c^{1/(v-1)}M^{v/(v-1)}
       \ge c^{1/(v-1)}(N/2)^{v/(v-1)}.
\end{align}
Since $y-x\le1/(mM)$, this proves~\eqref{eq:dio-disto}, with
$C_{v,c}=2^{v/(v-1)}c^{-1/(v-1)}$.

For the dimension bounds, rewrite the first inequality
in~\eqref{eq:dio-disto} as
\begin{align}
  \dF(x,y)\le c^{-1/v}|x-y|^{1/v}.
\end{align}
Applying this to families of covering sets gives $\dimF E\le v\dimH E$.
The second inequality in \eqref{eq:dio-disto} similarly gives
$\dimH E\le \frac{v-1}v\dimF E$.
These bounds show \eqref{eq:fa-dim-bounds}.
\end{proof}

The following lemma shows that sets of numbers with irrationality exponent
less than $v$ admit 
a countable cover by sets with uniform Diophantine constants.
\begin{lemma}\label{LZ}
If $x\in\Irr$ and $\mu_{\mathrm{irr}}(x)<v$, 
then $x\in D(v,1/j)$ for some integer
$j\ge1$.  
\end{lemma}
\begin{proof}
By the definition \eqref{irr},
only finitely many reduced fractions $p/q$ satisfy
$|x-p/q|<q^{-v}$, and we may choose $j\in\bbN$ such that
$q^v|x-p/q|\ge 1/j$ for all these finitely many fractions;
hence $x\in D(v,1/j)$ by \eqref{dio1}.
\end{proof}

\begin{proof}[Proof of Theorem~\ref{thm:dim-doubling}]
For each $v>2$, the sets $E\cap D(v,1/j)$, $j\ge1$, cover $E$ by \refL{LZ}.
Write $E_j:=E\cap D(v,1/j)$.  
By the countable stability of Hausdorff dimension for any metric,
\refL{Lstable}, we have
\begin{align}
  \dimH E=\sup_j\dimH E_j
  \qquad\text{and}\qquad
  \dimF E=\sup_j\dimF E_j.
\end{align}
Apply~\eqref{eq:fa-dim-bounds} to each $E_j$ and take
suprema to obtain
\begin{align}
 \frac{v}{v-1}\dimH E\le\dimF E\le v\dimH E.
\end{align}
Let $v\downarrow2$ to obtain 
$\dimF E=2\dimH E$,
and apply Theorem~\ref{thm:fa-transfer}.
\end{proof}

\begin{proof}[Proof of Theorem~\ref{thm:irr-spectrum}]
For $v>1$, let 
$W_v$ be the set of $x\in\Irr$ for which
$|x-p/q|<q^{-v}$ for infinitely many reduced fractions $p/q$.
For integers $q\ge1$ and $0\le p\le q$, define the intervals
\begin{align}\label{uk1}
 U^-_{p,q}&:=\bigl(\tfrac{p}q-q^{-v},\tfrac{p}q\bigr)\cap(0,1),\\
 U^+_{p,q}&:=\bigl(\tfrac{p}{q},\tfrac{p}{q}+q^{-v}\bigr)\cap(0,1).\label{uk2}
\end{align}
If a reduced fraction $r/s$ lies in either interval, then
\begin{align}\label{uk3} 
 \frac1{qs}\le\left|\frac rs-\frac pq\right|<q^{-v},
 \qquad\text{so }s>q^{v-1}.
\end{align}
Every rational separating two points of $U^\pm_{p,q}\cap\Irr$ lies
in $U^\pm_{p,q}$, and thus  \eqref{uk3} implies
$\diam_{\mathrm F}(U^\pm_{p,q}\cap\Irr)\le q^{1-v}$.

If $x\in\Irr$ and $|x-p/q|<q^{-v}$, then $0\le p\le q$.
Thus, for every $M\ge1$, the definition of $W_v$ gives
\begin{align}\label{uk4}
  W_v \subseteq \bigcup_{q\ge M} \bigcup_{p=0}^q 
\bigpar{(U_{p,q}^-\cap\Irr)\cup (U_{p,q}^+\cap\Irr)}.
\end{align}
For $\gd>0$ and $M$ with $M^{1-v}<\gd$, this cover has,
using \eqref{uk3}, Farey mesh less than $\gd$.  
Hence 
we have, for any $u>0$,
\begin{align}\label{uk5}
\Hb^{u,\gd}_{\mathrm F}(W_v)
&\le \sum_{q\ge M}\sum_{p=0}^q
\bigpar{\diamF(U_{p,q}^-\cap\Irr)^u+ \diamF(U_{p,q}^+\cap\Irr)^u}
\notag\\&
\le \sum_{q\ge M} 2(q+1) q^{u(1-v)}.
\end{align}
If $u(v-1)>2$, then the sum on the right-hand side converges, and thus,
letting first $M\to\infty$ and then $\gd\downto0$, we obtain
$\Hb^u_{\mathrm F}(W_v)=0$ for every such $u$.
Consequently,
\begin{equation}\label{eq:fa-upper-W}
 \dimF W_v\le\frac2{v-1}.
\end{equation}
For any $\tau\ge2$, use $J_\tau\subseteq W_v$ for every
$1<v<\tau$ (by the definition \eqref{irr}) and let $v\uparrow\tau$.  This gives the upper bound
$\dimF J_\tau\le2/(\tau-1)$.
In particular, $\dimF J_\infty=0$. 

For the reverse bound, 
we note first that
G\"uting's exact-exponent refinement of the
Jarn\'ik--Besicovitch theorem \cite{Guting63} gives
\begin{equation}\label{eq:jarnik-besicovitch}
 \dimH J_\tau=2/\tau\qquad(2\le\tau<\infty).
\end{equation}
(For $\tau=2$ this is immediate since $J_2$ has full Lebesgue measure
\cite[Theorem~198]{HardyW} and thus $\dimH J_2=1$.)
For each $v>\tau$, we have by \refL{LZ} the covering
$J_\tau=\bigcup_{j\ge1}(J_\tau\cap D(v,1/j))$.  
Then \eqref{eq:fa-dim-bounds} applies to each set in this covering,
which implies, by the countable stability \eqref{stable},
\begin{align}
 \dimF J_\tau\ge \frac{v}{v-1}\dimH J_\tau
                  =\frac{v}{v-1}\frac2\tau.
\end{align}
Letting $v\downarrow\tau$ proves the lower bound in \eqref{eq:irr-spectrum}.

It remains to consider the critical gauge for finite $\tau$.
For $\tau=2$, the inclusion $g_a(J_2)\subseteq\Ea$ and
\refT{thm:exceptional} give $\Hb_{h_2}(g_a(J_2))=0$.

Suppose in the remainder of the proof
$2<\tau<\infty$, and put $s:=2/\tau<1$ and $t:=2/(\tau-1)$.
For small $r>0$, set $u(r):=r^s/(\log(e/r))^2$.  For large $q$, define
$R_q$ by $u(R_q):=q^{-2}$.  Taking logarithms gives
$R_q=q^{-\tau+o(1)}$ as $q\to\infty$.

For a reduced fraction $p/q\in\oi$, define the intervals
\begin{align}\label{Bpq}
  B_{p,q}&:=\bigset{x\in\oi:|x-\tfrac{p}{q}|<R_q}, 
\\\label{Bupq}
B^u_{p,q}&:=\bigset{x\in\oi:|x-\tfrac{p}{q}|<u(R_q)=q^{-2}}. 
\end{align}
%
Let $\limsuppq B^u_{p,q}$ be the set of points belonging to
$B^u_{p,q}$ for infinitely many reduced fractions $p/q$.
By \eqref{qkqk+1}, every irrational $x\in(0,1)$ belongs to infinitely
many of the intervals $B^u_{p,q}$, so $\Irr\subseteq \limsuppq B^u_{p,q}$.
Similarly, $\WR:=\Irr\cap\limsuppq B_{p,q}$ is by \eqref{Bpq} the set of 
$x\in\Irr$ with $|x-p/q|<R_q$ for
infinitely many reduced fractions $p/q\in[0,1]$.
Since $R_q=q^{-\tau+o(1)}$, every point of $\WR$ has irrationality
exponent $\mu_{\irr}(x)\ge\tau$ by the definition \eqref{irr}.

We apply the mass transference principle of
Beresnevich and Velani \cite[Theorem~3, p.~991]{BV06},
taking there $X:=\oi$ (with the standard metric), $g(r):=r$, $f(r):=u(r)$, 
and $\set{B_i}:=\set{B_{p,q}}$ (rearranged into a single sequence),
noting that $u(r)/r$ is monotone near zero (which is enough).
The condition $\Hb^1(B\cap\limsuppq B^u_{p,q})=\Hb^1(B)$ for any interval
$B\subseteq\oi$ holds because, as just noted, $B\setminus\limsuppq B^u_{p,q}$
is a subset of $\bbQ$ and thus is countable.
Hence \cite[Theorem~3, p.~991]{BV06} applies and yields, in particular,
\begin{align}
\Hb_u(\WR)=\Hb_u(\limsuppq B_{p,q})=\Hb_u(\oi).
\end{align}
Furthermore, $\Hb_u(\oi)=\infty$ by \refL{lem:gauge-comparison}
since $u(r)/r\to\infty$ as $r\downarrow0$.  
Thus
$\Hb_u(\WR)=\infty$.  
On the other hand,
$\sum_{q\ge2}(q+1)u(2q^{-\tau})<\infty$, so 
it follows by arguing as in \eqref{uk5} that
$\Hb_u(W_\tau)=0$.
Thus $V:=\WR\setminus W_\tau$ has infinite $\Hb_u$-measure.
Moreover, $V\subseteq J_\tau$. Indeed, as noted above,
every $x\in\WR$ has $\mu_{\irr}(x)\ge\tau$, whereas
$\mu_{\irr}(x)>\tau$ implies $x\in W_\tau$ by the definition of the latter.

Alternatively,
the assertion $\Hb_u(V)=\infty$ also follows from
Beresnevich, Dickinson and Velani~\cite[Theorem~3]{BDV01},
taking $m=n=k=1$, $\delta=0$, $\psi(q)=R_q$ for large (real) $q$, and
$\varphi(q)=q^{-\tau}$ in their notation.
Their condition~(A), $\varphi(q)\le\psi(q\log q)$
for large $q$,
follows from the monotonicity of $u$ near zero, since
\begin{align}
  u(\varphi(q))
  =\frac{q^{-2}}{(1+\tau\log q)^2}
  \le (q\log q)^{-2}
  =u(\psi(q\log q)).  
\end{align}

If $x\in V$, then $x\notin W_\tau$, and thus
$|x-p/q|\ge q^{-\tau}$ with only finitely many exceptions.  
Hence, recalling \eqref{dio1}, $V\subseteq\bigcup_{j\ge1}
D(\tau,1/j)$, and thus $V_j:=V\cap D(\tau,1/j)$ has positive
$\Hb_u$-measure for some $j$.  
Let $F\subseteq V_j$ and consider a countable cover of $F$ by subsets $F_i$
of $F$.
The upper bound in \eqref{eq:dio-disto} yields
$\diam F_i \ll_{\tau,j} (\diamF F_i)^{\tau/(\tau-1)}$
for each such subset; hence we obtain, 
using $s\tau/(\tau-1)=2/(\tau-1)=t$
 and \eqref{eq:fa-transfer},
 \begin{align}\label{nob1}
     \Hb^s(F)\ll_{\tau,j}\Hb^t_{\mathrm F}(F)
  =\bigl(\log(1/a)\bigr)^t\Hb_{h_t}(g_a(F)),
\qquad F\subseteq V_j.
 \end{align}
As $u(r)=o(r^s)$ as $r\downto0$, 
\eqref{nob1} and \refL{lem:gauge-comparison} show that $\Hb_u(F)=0$ whenever
$F\subseteq V_j$ and 
$\Hb_{h_t}(g_a(F))<\infty$.  
If the restriction of
$\Hb_{h_t}$ to $g_a(J_\tau)$ were
$\sigma$-finite, then there would exist 
a countable cover $\set{U_i}$ of $g_a(J_\tau)$ 
by sets of finite $\Hb_{h_t}$-measure,
but then  the inverse images $V_j\cap g_a^{-1}(U_i)$ would form
a countable cover of $V_j$ by $\Hb_u$-null sets.  
This contradicts $\Hb_u(V_j)>0$.
\end{proof}

\begin{remark}\label{rem:irr-critical}
The measure comparison in Theorem~\ref{thm:parameter-transfer} does not
extend to all subsets of $J_2$.  Indeed, $J_2$ has full Lebesgue measure
in $(0,1)$, whereas Theorem~\ref{thm:exceptional} gives
\begin{align}
  \Hb^1(J_2)=1,\qquad \Hb_{h_2}(g_a(J_2))=0.
\end{align}

The set $J_3$ has Euclidean Hausdorff dimension $2/3$
by \eqref{eq:jarnik-besicovitch}, 
while its parameter
image $g_a(J_3)$ has logarithmic dimension $1$ and non-$\sigma$-finite
$h_1$-measure by \refT{thm:irr-spectrum}.
\end{remark}

\begin{remark}[Sturmian subshifts]\label{rem:sturmian}
For $\rho\in\Irr$, put
\begin{equation}
  w_n:=\floor{(n+1)\rho}-\floor{n\rho},\qquad n\in\bbZ.
\end{equation}
Thus $w_n=1$ if $\{n\rho\}\ge1-\rho$ and $w_n=0$ otherwise.
Since $\ceil{n\rho}=1+\floor{n\rho}$ for $n\ge1$, summation by parts
in \eqref{eq:ga-def} gives
\begin{equation}
  g_a(\rho)=(1-a)\Bigl(1+\sum_{n\ge1}w_n a^n\Bigr).
\end{equation}
Let $\Omega_\rho$ be the \emph{Sturmian subshift} of slope $\rho$, i.e., the
closure in $\set{0,1}^\bbZ$ of the shift orbit of $w:=(w_n)_{n\in\bbZ}$.
The \emph{subwords of length $n$} of $\Omega_\rho$ are the blocks of $n$
consecutive symbols occurring in its elements.  These are precisely the
blocks $w_j\cdots w_{j+n-1}$, $j\in\bbZ$, since any element of
$\Omega_\rho$ agrees on any finite interval with some shift of $w$.

Let $x<y$ belong to $\Irr$.  By Beckus, Bellissard and
Thomas~\cite[Proposition~3.7]{BBT26}, $\Omega_x$ and $\Omega_y$ have
the same subwords of length $n$ if and only if $x$ and $y$ lie between
the same two consecutive terms of the Farey sequence of order $n$.
This means that no rational with denominator at most $n$ lies in
$(x,y)$, i.e., that $n<Q(x,y)$.
As a consequence 
\cite[Theorem~3.8]{BBT26}, the map
$\rho\mapsto\Omega_\rho$ is an isometry, provided
we as in \cite[Proposition~2.1]{BBT26}
take the distance between two distinct subshifts to be $1/m$,
where $m$ is the length of a shortest subword occurring in only one
of them. 
Unfortunately, there seems to be a minor error in \cite{BBT26}, where this
metric in \cite[Proposition~2.1]{BBT26}
is confused with the Hausdorff distance defined on the preceding page.
However, these two versions of a Hausdorff distance on the space of Sturmian
subshifts are equal within a factor 2, so the difference is not important
for us. We can use either of the metrics, and then
it follows from \eqref{nov7} that
\begin{equation}
  \dimH\{\Omega_\rho:\rho\in J_\tau\}=\frac{2}{\tau-1},
  \qquad 2\le\tau\le\infty.
\end{equation}
Moreover, by \refTs{thm:fa-transfer} and~\ref{thm:irr-spectrum},
the restriction of $\Hb^{2/(\tau-1)}$ to this set is zero for $\tau=2$
and non-$\sigma$-finite for $2<\tau<\infty$.
\end{remark}

\medskip
{\scriptsize
This paper was funded by the Swedish Research Council and the Knut and Alice Wallenberg Foundation.\par}

\end{document}